\documentclass[12pt]{extarticle}

\usepackage{booktabs} 

\usepackage{amsmath,amssymb,amsthm}
\usepackage{bbm}
\usepackage[margin=1in]{geometry}
\usepackage{graphicx}
\usepackage{hyperref}
\usepackage[utf8]{inputenc}
\usepackage[T1]{fontenc}
\usepackage{mathtools}
\usepackage[english]{babel}

\usepackage{placeins}
\usepackage{hyperref}
\hypersetup{
    colorlinks,
    linkcolor={blue!80!black},
    citecolor={blue},
    urlcolor={black}
}

\usepackage{xcolor}

\usepackage{xcolor}

\usepackage{enumitem}

\usepackage{float}

\usepackage{tikz}
\usetikzlibrary{arrows.meta, patterns}

\usepackage{cancel}

\usepackage{breqn}

\let\div\relax
\DeclareMathOperator{\div}{div}

\DeclareMathOperator{\Range}{Range}

\usepackage{lmodern}
\usepackage{fix-cm}

\DeclareMathSizes{14}{14}{9}{7}

\numberwithin{equation}{section}

\newcommand{\keywords}[1]{\par\addvspace{2\baselineskip}\noindent\textbf{Keywords:} #1}

\newcommand{\bH}{\mathbf{H}}
\newcommand{\bL}{\mathbf{L}}
\newcommand{\bu}{\mathbf{u}}
\newcommand{\bw}{\mathbf{w}}
\newcommand{\bv}{\mathbf{v}}
\newcommand{\bz}{\mathbf{z}}
\newcommand{\bX}{\mathbf{X}}
\newcommand{\bZ}{\mathbf{Z}}
\newcommand{\bY}{\mathbf{Y}}
\newcommand{\bV}{\mathbf{V}}

\newcommand{\bG}{\mathbf{G}}
\newcommand{\bF}{\mathbf{F}}
\newcommand{\bC}{\mathbf{C}}
\newcommand{\bB}{\mathbf{B}}
\newcommand{\bbf}{\mathbf{f}}
\newcommand{\bg}{\mathbf{g}}
\newcommand{\bh}{\mathbf{h}}
\newcommand{\by}{\mathbf{y}}

\newcommand{\bphi}{\boldsymbol{\varphi}}
\newcommand{\bpsi}{\boldsymbol{\psi}}

\newcommand{\bomega}{\boldsymbol{\omega}}
\newcommand{\bvarphi}{\boldsymbol{\varphi}}

\newcommand{\bvarrho}{\boldsymbol{\varrho}}

\newcommand{\bchi}{\boldsymbol{\chi}}

\newcommand{\bSigma}{\mathbf{\Sigma}}

\newcounter{statementcounter}

\newtheoremstyle{customnormal}
  {\topsep}
  {\topsep}
  {\normalfont}
  {}
  {\bfseries}
  {.}
  {.5em}
  {\thmname{#1}\thmnumber{ \thestatementcounter}\thmnote{ (\normalfont#3)}}

\theoremstyle{customnormal}
\newtheorem{mytheorem}[statementcounter]{Theorem}
\newtheorem{myproposition}[statementcounter]{Proposition}
\newtheorem{mylemma}[statementcounter]{Lemma}
\newtheorem{mycorollary}[statementcounter]{Corollary}
\newtheorem{mydefinition}[statementcounter]{Definition}

\newcommand{\msc}[1]{\par\smallskip\noindent\textbf{Mathematics Subject Classification:} #1\par}

\title{Qualitative Properties of a Nonlinear Fluid--Structure Interaction Model on Nonsmooth Domains}

\author{
George Avalos\thanks{Department of Mathematics, University of Nebraska-Lincoln, Lincoln, NE. \href{mailto:gavalos2@unl.edu}{\texttt{gavalos2@unl.edu}}  }
\and 
Yuhao Mu\thanks{Department of Mathematics, North Carolina State University, Raleigh, NC. \href{mailto:ymu3@ncsu.edu}{\texttt{ymu3@ncsu.edu}} }
}
\date{}

\begin{document}
\maketitle

\begin{abstract}
In this work we provide new qualitative well-posedness results for a well known, nonlinear fluid--structure model. This fluid--structure interaction (FSI) constitutes a coupled parabolic--hyperbolic system. (Each of these PDE components evolves on its own distinct geometry.) The coupling between these two distinct PDE dynamics occurs across a boundary interface that is assumed to be merely Lipschitz. In particular, the FSI is a coupling of Navier--Stokes flow with a system of linear elasticity. We apply a novel pressure elimination method that ultimately allows for an explicit operator representation of this coupled PDE over such nonsmooth geometries. This new pressure elimination methodology was recently used in the linear case. To deal with the Navier-Stokes and associated boundary nonlinearities we adopt a nonlinear approximating semigroup formulation of a certain truncated problem, and give a new proof of maximality via a mixed variational form for the static nonlinear PDE, to obtain well-posedness in general Lipschitz domains. In addition, we show local in time well-posedness for strong solutions of the time-varying PDE. Our well-posedness methodology has future implications in the derivation of mixed finite element methods for this (initially static) fluid--structure PDE system.
\end{abstract}

\keywords{Nonlinear fluid--structure interaction, parabolic--hyperbolic, nonlinear mixed variational form, pressure elimination, Lipschitz boundary, nonlinear semigroups}

\msc{35B65, 74F10, 35Q35, 35Q74}

\section{Introduction}

In this work, we consider a nonlinear partial differential equation system which has been invoked in the literature to model various systems in the nonlinear sciences. To wit, here we consider a model of fluid--structure interaction on a bounded domain $\Omega \in \mathbb{R}^n$, $n = 2, 3$, where $\Omega$ is comprised of two domains $\Omega_f$ and $\Omega_s$. Physically: an evolving elastic solid over the geometry $\Omega_s$ is fully immersed in a fluid-occupying domain $\Omega_f,$ with the interaction taking place on the boundary of the solid $\Gamma_s$. The dynamics of the solid is described by a linear elastic equation (hyperbolic) in displacement $\bw$, while the dynamics of the fluid velocity $\bu$ is modeled by Navier-Stokes flow.

The governing PDE model is well-known in the physical and mathematical literature (\cite{lions1969quelques, moubachir2006moving, fernandez2003block, du2003analysis, coutand2005motion, feireisl2003rigid, barbu2007existence}); it arises in applications such as cell biology, mechanics and fluid dynamics. The interest in the model piqued by its analytical difficulties: first of all the nontrivial coupling of the boundary interchange rules out use of the Leray-Helmholtz projection onto divergence-free spaces. Other analytical obstacles include: the lack of trace regularity of the boundary flux terms for finite energy solutions, which has necessitated the use of microlocal methods for the existence of energy-level solutions (see \cite{barbu2007existence}, \cite{barbu2008smoothness}); and the fact that the operator representation of this system is not associated to a nonlinear semigroup due to lack of dissipativity (hence requiring approximation techniques). We consider the fluid--structure system as it appears in \cite{barbu2007existence} and \cite{barbu2008smoothness}, without any smoothing effects in terms of structural damping, in contrast to other systems such as in \cite{beirao2004strong, boulakia2004these} which allow standard trace theory to be applicable. However, unlike in \cite{barbu2007existence, barbu2008smoothness}, we impose only Lipschitz continuity on the geometry. The analysis can be seen as a nonlinear version of linear hyperbolic-parabolic problems that use similar techniques; see for e.g. \cite{avalos2008maximality, avalos2007semigroup}, \cite{avalos2008maximality}. For other treatments of this type of system see, for e.g.: \cite{raymond2014fsi}. \cite{desjardins2001weak}, \cite{grandmont2002existence}, \cite{bociu2011linearization}, \cite{kukavica2011strong}, \cite{kukavica2024local}; also for the 2D--3D version we have \cite{chueshov2013unsteady}, for 1D-2D see \cite{beirao2004strong}.

\begin{figure}[htbp]
  \centering
  \includegraphics[scale=1]{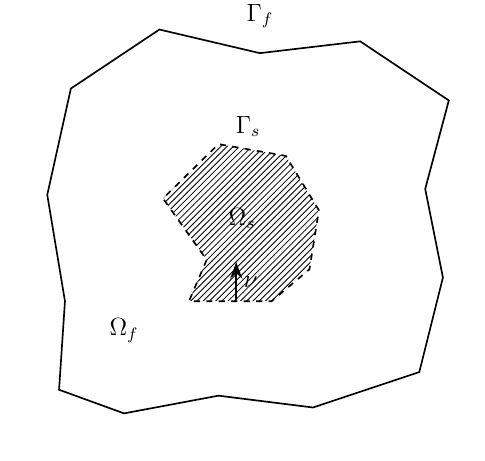}
  \vspace{-0.5cm} 
  \caption{The fluid-structure geometry.}
  \label{fig:fsi_geometry_nl}
\end{figure}

Specifically: we consider the following PDE model of fluid--structure interaction defined by the variables $(\bu, \bw, \bw_t, p)$ :
\begingroup
  \setlength{\jot}{2pt}
  \begin{subequations}
  \begin{alignat}{2}
    \bu_t - \div(\varepsilon(\bu)) + (\bu  \cdot  \nabla)\bu + \nabla p = 0,
    &&\quad \text{in }\Omega_f\times(0,T),
      \label{eq:fsif1_nl}\\
    \div(\bu) = 0,
    &&\quad \text{in }\Omega_f\times(0,T),
      \label{eq:fsif2_nl}\\
    \bw_{tt} - \div(\sigma(\bw)) + \bw = 0,
    &&\quad \text{in }\Omega_s\times(0,T),
      \label{eq:fsif3_nl}\\
    \bu = 0,
    &&\quad \text{in }\Gamma_f\times(0,T),
      \label{eq:fsif4_nl}\\
    \bw_t = \bu,
    &&\quad \text{on }\Gamma_s\times(0,T),
      \label{eq:fsif5_nl}\\
    \sigma(\bw)\cdot\nu = \varepsilon(\bu)\cdot\nu - p\,\nu - \tfrac12\,(\bu  \cdot  \nu)\,\bu,
    &&\quad \text{on }\Gamma_s\times(0,T),
      \label{eq:fsif6_nl}\\
    [\bu(0, \cdot), \bw(0, \cdot), \bw_{t}(0, \cdot)] = [\bu_0, \bw_0, \bz_0],
    &&\quad \text{in }\bH.
      \label{eq:fsif7_nl}
  \end{alignat}
  \end{subequations}
\endgroup

Here, $\bH$ is the ``natural'' finite energy space, specified in \eqref{natural_energy_space} below. The specific setup is as follows. Let $\Omega \subset \mathbb{R}^n$, $n = 2, 3$ be a bounded Lipschitz domain with an interior region $\Omega_s$ (a domain occupied by an elastic solid), and an exterior region $\Omega_f$ (a domain filled with viscous incompressible fluid). A canonical example is shown in Figure~\ref{fig:fsi_geometry_nl}. The boundary $\partial\Omega_f$ can be decomposed as $\partial\Omega_f = \Gamma_s \cup \Gamma_f, \Gamma_s \cap \Gamma_f = \emptyset$. Specifically, $\Gamma_f$ is the outer boundary of the domain $\Omega_f$; the interface $\Gamma_s$ is both the boundary of the region $\Omega_s$ and also the interior boundary of $\Omega_f$. We let $\bu$ be a vector-valued function in $\Omega_f \times [0, T]$ which represents the velocity of the fluid, and $p$ a scalar-valued function that represents the pressure. We let $\bw$ and $\bw_t$ be the displacement and the velocity functions, respectively, of the elastic solid $\Omega_s$. As depicted in Figure~\ref{fig:fsi_geometry_nl}, in our convention $\nu$ is the unit outward normal on $\Gamma_s$ which is \emph{outward} with respect to $\Omega_f$ but \emph{inward} with respect to $\Omega_s$.

\vspace{0.2cm}

\textbf{Outline and goals:} The main goal of this paper is to use a nonlinear version of a pressure elimination method first introduced in \cite{avalos_mu_2026}, and in conjunction with operator theoretic methods, to show several notions of well-posedness: (i) the static resolvent PDE (both truncated and non-truncated); (ii) the global nonlinear semigroup well-posedness of each truncated PDE system; (iii) the local-in-time well-posedness of an explicit operator representation of the full PDE, $\bY_t = \mathcal{A}\bY$ for $\mathcal{A} : D(\mathcal{A}) \subset \bH \to \bH$, where the input has only fluid and structure variables. Here, $\mathcal{A}$ is the operator which abstractly models the spatial dynamics and coupling.

In the course of our work, we establish that our explicit operator representation is well-defined, and maximal. The proof of maximality (using a nonlinear mixed variational version of the Babu\v{s}ka--Brezzi theorem) establishes the well-posedness of solutions to the associated mixed variational formulation for the static resolvent PDE. This mixed formulation is directly applicable to finite element methods (FEM) for the nonlinear coupled PDE system \eqref{eq:fsif1_nl}--\eqref{eq:fsif7_nl}. 

To overcome the obstacle that modeling operator $\mathcal{A}$ is not dissipative, hence ruling out its treatment by nonlinear semigroup theory, we adopt an approximation method via truncated systems, in the style of \cite{yoshida1984nonlinear} or \cite{barbu2007existence}. The maximality of the associated static PDE representation is proved for both the truncated $\mathcal{A}_m$ and non-truncated $\mathcal{A}_m$, while $\omega$-dissipativity is proved for $\mathcal{A}_m$. Each truncated evolution system is shown to generate a quasi-contraction semigroup, while we can also show the local-in-time well-posedness in the Hadamard sense of the non-truncated abstract PDE system $\bY_t = \mathcal{A}\bY$ for a sufficient fractional parameter of the truncation. The solutions are classical strong solutions local in time, and due to the explicit operator representation, correspond with a mixed variational FEM.

Our result is quite different in methodology from previous results that establish global well-posedness of energy-level and strong solutions of the fluid--structure PDE system \eqref{eq:fsif1_nl}--\eqref{eq:fsif7_nl}: see \cite{barbu2007existence} and \cite{barbu2008smoothness}, related truncation methods as in \cite{yoshida1984nonlinear}, and also the previous proofs of explicit semigroup well-posedness via pressure elimination methods, as in e.g. \cite{avalos2007semigroup}, \cite{avalos2009semigroup}, \cite{avalos2008maximality}, \cite{avalos2014mixed}, \cite{bociu2015linearization}, \cite{avalos2025poroelastic}, \cite{sviridyuk2022avalostr}; also \cite{avalos2015rational}, \cite{geredeli2025_spectral} deal with a 2D--3D fluid--structure PDE system. As we said, our well-posed mixed variational formulation is potentially also the basis for an FEM of the mixed variational type, where there is no divergence-free requirement on the space of test functions.

Instead of these previous approaches, we use the new method of pressure elimination introduced in \cite{avalos_mu_2026}, adapted to the nonlinear setting, and also introduce novelties in the use of nonlinear mixed variational forms, and approximation by truncation methods. This eventually enables novel well-posedness results (at the explicit semigroup level) for general Lipschitz bounded domains.

\vspace{0.2cm}

\textbf{Notation:} in the following, vector-valued functions and spaces of such functions (excepting the unit normal $\nu$) will be denoted with boldface. For example, we denote $\bH^{1}(\Omega) \equiv [H^{1}(\Omega)]^n$. We define the energy space:
\begin{equation*}\label{natural_energy_space}\bH = \bH_{f} \times \bH^{1}(\Omega_s) \times \bL^{2}(\Omega_s),\end{equation*}
with the fluid component space being defined as:
\begin{equation*}\bH_{f}\equiv\{\bu \in \bL^{2}(\Omega_f) : \div (\bu) = 0, \bu \cdot \nu|_{\Gamma_f} \,=\, 0 \},\end{equation*}
where we are using the fact that if $\bu \in \bL^{2}(\Omega_f)$ and $\div(\bu) \in L^{2}(\Omega_f)$, one has $\bu \cdot \nu|_{\partial\Omega_f} \in H^{-1/2}(\partial\Omega_f)$, and so $\bH_f$ is well-defined (see \cite{constantin1988navier}). Recall also that the stress and strain tensors are:
\begin{align}
\sigma(\mathbf{w}) &= \lambda_{s}\,\mathrm{tr}\big(\varepsilon(\mathbf{w})\big)\,I
                     + 2\mu\,\varepsilon(\mathbf{w}),
    \label{eq:stress_tensor_nl} \\[4pt]
\varepsilon(\mathbf{w}) &= \tfrac{1}{2}\big(\nabla \mathbf{w}
                        + (\nabla \mathbf{w})^{T}\big).
    \label{eq:strain_tensor_nl}
\end{align}
We also have $\bH$ is a Hilbert space with the following norm inducing inner product:
\begin{equation}\left( \begin{bmatrix}\bu\\ \bw\\ \bz\end{bmatrix}, \begin{bmatrix}\tilde{\bu}\\ \tilde{\bw}\\ \tilde{\bz}\end{bmatrix} \right)_{H} = (\bu, \tilde{\bu})_{\Omega_f} + (\bw, \tilde{\bw})_{1, \Omega_s} + (\bz, \tilde{\bz})_{\Omega_s},\end{equation}
where $(\mathbf{f}, \mathbf{g})_{\Omega} = \int_{\Omega}\mathbf{f}\cdot\mathbf{g}\,d\Omega$, and:
\begin{equation}
(\bu, \tilde{\bu})_{1, \Omega_f} = (\varepsilon(\bu), \varepsilon(\tilde{\bu}))_{\Omega_f} \quad \text{ : } \quad (\bw, \tilde{\bw})_{1, \Omega_s} = (\varepsilon(\bw), \sigma(\tilde{\bw}))_{\Omega_s} + (\bw, \tilde{\bw})_{\Omega_s}.
\end{equation}
In addition, we define the space of fluid test functions:
\begin{equation}\label{test_fcns_nl}
\bSigma \equiv \{\bvarphi \in \bH^{1}(\Omega_f) : \bvarphi|_{\Gamma_f} = 0 \},\end{equation}
which is topologized with respect to the norm $|\cdot|_{1, \Omega_f}$ induced by $(\bvarphi, \tilde{\bvarphi})_{1, \Omega_f}$ which is equivalent to the usual $\bH^{1}(\Omega_f)$ norm via Korn's inequality and Poincar\'e's inequality. Similarly we have $\bH^{1}(\Omega_s)$ is topologized with respect to the norm $|\cdot|_{1, \Omega_s}$ given by $(\bw, \tilde{\bw})_{1, s}$ which is equivalent to the usual Sobolev $\bH^{1}(\Omega_s)$ norm by Korn's inequality (see \cite{kesavan1989topics}):
\begin{equation}
(\varepsilon(\bw), \varepsilon(\bw))_{\Omega_s} \,+\, (\bw, \bw)_{\Omega_s} \;\geq\; c \|\bw\|_{\bH^{1}(\Omega_s)}^2 \text{ where } c \geq 0,
\end{equation}
where in the following we use $\|\cdot\|_{k, \Omega}$ to denote the Sobolev norm $\|\cdot\|_{\bH^{k}(\Omega)}$ of order $k$ over domain $\Omega$.

\section{Nonlinear method of pressure elimination}
\label{newmethod_nl}
In this section, we present a nonlinear version of the pressure elimination and recovery method that was constructed in \cite{avalos_mu_2026}, which dealt with the linear version of this problem. This pressure elimination method will enable us to prove explicit semigroup generation for the truncated version of the original PDE \eqref{eq:fsif1_nl}--\eqref{eq:fsif7_nl}, in general Lipschitz domains. It also enables an explicit operator-based representation of the non-truncated PDE.

In particular, earlier elimination methods entailed a characterization of the FSI pressure as the solution of a mixed elliptic BVP, and its subsequent resolution via elliptic regularity (see e.g., \cite{avalos2007semigroup}, \cite{barbu2007existence},  \cite{barbu2008smoothness}, \cite{avalos2008maximality}, \cite{avalos2009semigroup}, \cite{avalos2014mixed}, \cite{ignatova2014nonlinearity}, \cite{bociu2015linearization}, \cite{avalos2025poroelastic}, \cite{sviridyuk2022avalostr}; for 2D--3D versions see  \cite{avalos2015rational}, \cite{geredeli2025_spectral}). Consequently, it was necessary that domain pair $\{ \Omega_f, \Omega_s \}$ be $C^2$. See also \cite{avalos_mu_2026} for a more detailed explanation and comparison of the different pressure elimination methods.

To obtain a valid fluid--structure semigroup generator for general Lipschitz pair $\{ \Omega_f, \Omega_s \}$, we apply a nonlinear version of the new method of pressure elimination introduced in \cite{avalos_mu_2026}. In both linear and nonlinear versions, the pressure variable is eliminated in a manner that does not depend on any underlying elliptic regularity, in contrast to prior approaches such as in \cite{avalos2008maximality}, \cite{avalos2007semigroup} \cite{avalos2009semigroup} that require sufficiently smooth geometric assumptions.

We will denote the trilinear form as:
\begin{equation}\label{eq:b_definition}
  b(\bomega;\bpsi,\bvarphi)
  \equiv
  \bigl((\bomega\cdot\nabla)\bpsi,\bvarphi\bigr)_{\Omega_f}
  -
  \frac12\left\langle (\bomega\cdot\nu)\bpsi,\bvarphi\right\rangle_{\Gamma_s},
  \qquad \forall \bomega, \bpsi, \bvarphi \in \bSigma.
\end{equation}
where we note skew-symmetry if $\bomega$ is divergence-free. We note that in the case of $\bu$ that is divergence free, integration by parts on the nonlinear term yields: \[((\bu \cdot \nabla)\bu, \bvarphi)_{\Omega_f} = \frac{1}{2}[((\bu \cdot \nabla)\bu, \bvarphi)_{\Omega_f} - ((\bu \cdot \nabla)\bvarphi, \bu)_{\Omega_f}] + \frac{1}{2}\langle(\bu \cdot \nu)\bu, \bvarphi\rangle_{\Gamma_s}\]
which gives the identity $b(\bu; \bu, \bvarphi) = \frac{1}{2}[((\bu \cdot \nabla)\bu, \bvarphi)_{\Omega_f} - ((\bu \cdot \nabla)\bvarphi, \bu)_{\Omega_f}]$.

To detail our novel pressure elimination method, assume for the time being that the FSI solution variables have the regularity needed in the various operations undertaken during the following process of elimination. Multiplying both sides of the fluid PDE component~\eqref{eq:fsif1_nl} by $\bv \in \bV$, where \begin{equation}\label{test_space_nl}\bV\equiv \{\bv \in \bH^{1}(\Omega_f) : \bv|_{\Gamma_f} \,= 0,\; \div(\bv) = 0) \}\end{equation} and integrating by parts, we get:
\begin{align}
(\bu_t, \bv)_{\Omega_f} &=
(\div(\varepsilon(\bu)), \bv)_{\Omega_f} - (\nabla p, \bv)_{\Omega_f} - ((\bu \cdot \nabla)\bu, \bv )_{\Omega_f} \nonumber\\
& = \langle \varepsilon(\bu) \cdot \nu, \bv\rangle_{\Gamma_s} - (\varepsilon(\bu), \varepsilon(\bv))_{\Omega_f}
- \langle p, \bv \cdot \nu\rangle_{\Gamma_s} + \cancel{(p, \div(\bv))_{\Omega_f}} \nonumber\\
& \quad - [b(\bu; \bu, \bv) + \frac{1}{2}\langle(\bu \cdot \nu)\bu, \bv\rangle_{\Gamma_s}] \nonumber\\
& = \langle \varepsilon(\bu) \cdot\nu - p\nu - \frac{1}{2}\langle(\bu \cdot \nu)\bu, \bv\rangle_{\Gamma_s} - (\varepsilon(\bu), \varepsilon(\bv))_{\Omega_f} -b(\bu; \bu, \bv)\nonumber\\
& = \langle \sigma(\bw) \cdot\nu, \bv\rangle_{\Gamma_s} - (\varepsilon(\bu) , \varepsilon(\bv))_{\Omega_f} -b(\bu; \bu, \bv),\label{integ_by_parts_nl}
\end{align}
where in the integration by parts in \eqref{integ_by_parts_nl}, we apply the matching of fluxes in~\eqref{eq:fsif6_nl}. Then Riesz representation gives:
\begin{equation}
    \bu_t = \mathcal{F}([\bu, \bw]) \in \bV', \label{riesz_nl}
\end{equation}
where 
\begin{equation}
\begin{split}
     \langle \mathcal{F}([\bu, \bw]), \bv \rangle &= -(\varepsilon(\bu), \varepsilon(\bv))_{\Omega_f} + \langle \sigma(\bw) \cdot\nu, \bv\rangle_{\Gamma_s} -b(\bu; \bu, \bv)
    \quad \text{for all }\bv \in \bV.
    \label{F_equation_nl}
\end{split}
\end{equation}
On the other hand by the fluid PDE component~\eqref{eq:fsif1_nl}, we have for all \begin{equation}\widetilde{\bv} \in \mathcal{V} \equiv \{\widetilde{\bv} \in \bH_{0}^{1}(\Omega_f) : \div(\widetilde{\bv}) = 0 \text{ in } \Omega_f \}:\end{equation}
\begin{equation*}
\begin{split}
-(\bu_t - \div(\varepsilon(\bu) ) + (\bu \cdot \nabla)\bu, \widetilde{\bv})_{\Omega_f} &= (\nabla p , \widetilde{\bv})_{\Omega_f} \\&= \cancel{\langle p\nu, \widetilde{\bv}\rangle_{\partial\Omega_f}} - (p, \div(\widetilde{\bv}))_{\Omega_f} = 0,
\end{split}
\end{equation*}
hence giving us $\bu_{t} - \div(\varepsilon(\bu)) + (\bu \cdot \nabla)\bu \in \mathcal{V}^{\perp}$, where
\begin{equation}\mathcal{V}^{\perp} \equiv \{\boldsymbol{\xi} \in \bH^{-1}(\Omega_f) : \langle \boldsymbol{\xi}, \widetilde{\bv}\rangle = 0 \text{ for all } \widetilde{\bv} \in \mathcal{V} \}.\end{equation}
Then for $p \in L^{2}(\Omega_f)$ having the decomposition $p = q + c$, where
\begin{equation}
    q \in \hat{L}^{2}(\Omega_f) \equiv \{ \widetilde q \in L^{2}(\Omega_f) : \int_{\Omega_f} \widetilde q \, d\Omega_f = 0 \},
\end{equation}
and
\begin{equation}
    c \equiv \text{constant},
\end{equation}
we can apply the classic representation theorem of de Rham (see e.g. Lemma 2.2.2., p. 75 in \cite{sohr2012navier}) to obtain the existence of a continuous map, $\mathcal{L} : \mathcal{V}^{\perp} \to \hat{L}^{2}(\Omega_f)$ (where orthogonal complement $\mathcal{V}^{\perp} \subset \bH^{-1}(\Omega_f))$ such that the image
\begin{equation}
\begin{alignedat}{2}
\mathcal{L}(\div(\varepsilon(\bu)) - (\bu \cdot \nabla)\bu- \bu_t)
  &=\;&&
    q\quad\text{in }\hat{L}^{2}(\Omega_f),
\end{alignedat}
\label{orthogonal_nl}
\end{equation}
gives
\begin{equation}
\begin{alignedat}{2}
\bu_t - \div(\varepsilon(\bu)) + (\bu \cdot \nabla)\bu + \nabla q
  &=\;&&
    0\quad\text{in }\Omega_f.
\end{alignedat}
\label{newfluideq_nl}
\end{equation}
Application of~\eqref{riesz_nl} and~\eqref{orthogonal_nl} then gives
\begin{equation}
\label{result_deRham}
\begin{alignedat}{2}
q &= \mathcal{L}[\div(\varepsilon(\bu)) - (\bu \cdot \nabla)\bu - (\mathcal{F}([\bu, \bw]))]\\
  &= \mathcal{L}(\mathcal{P}[ \div(\varepsilon(\bu))  - (\bu \cdot \nabla)\bu]) - \mathcal{L}(\mathcal{P}  \mathcal{F}([\bu, \bw])),
\end{alignedat}
\end{equation}
where $\mathcal{P} : \bH^{-1}(\Omega_f) \to \mathcal{V}^{\perp}$ is the projection onto $\mathcal{V}^{\perp}$. (Note that the last term of the right hand side of \eqref{result_deRham} is well-defined if $\mathcal{F}([\bu, \bw]) \in \bL^{2}(\Omega_f)$.) We consequently define the nonlinear maps $\bG_1$ and $\bG_2$ as
\begin{equation}
    \bG_{1}\bu \equiv -\nabla \mathcal{L}(\mathcal{P}[ \div(\varepsilon(\bu)) - (\bu \cdot \nabla)\bu] ),
\label{G1_map_nl}
\end{equation}
\begin{equation}
    \bG_{2}([\bu, \bw]) \equiv \nabla \mathcal{L} ( \mathcal{P}  \mathcal{F}([\bu, \bw])),
\label{G2_map_nl}
\end{equation}
where these expressions and ~\eqref{newfluideq_nl} give a re-writing of the fluid PDE component of the system (1.1a-1.1c) in terms of $\bu$ and $\bw$ alone, with the pressure eliminated:
\begin{equation}
\begin{alignedat}{2}
\bu_t = \div(\varepsilon(\bu)) - (\bu \cdot \nabla)\bu + \bG_{1}\bu + \bG_{2}([\bu, \bw]) &&\quad\text{in }(0, T) \times \Omega_f.
\end{alignedat}
\end{equation}

\section{Nonlinear semigroup generation for the truncated problem}
\subsection{The explicit form of the fluid--structure generator}
In the following section, we use the pressure elimination method in Section~\ref{newmethod_nl} to re-write both the original PDE and the truncated PDE in terms of a nonlinear evolution equation of the form $\bY_{t}(t) = \mathcal{A}\bY(t)$ and $(\bY_{m})_{t}(t) = \mathcal{A}_{m}\bY_{m}(t)$ respectively, where the pressure is written in terms of nonlinear solution maps $\bG_1$ and $\bG_2$. For simplicity, we define the fluid--structure system and also domain of definition for $\mathcal{A}$ rather than $\mathcal{A}_m$, indicating the small adjustments needed for the second case.

We define $\bz = \bw_t$, so as to re-write the fluid--structural system of \eqref{eq:fsif1_nl}--\eqref{eq:fsif7_nl} as
\begin{equation}\frac{d}{dt} \begin{bmatrix}\bu\\ \bw\\ \bw_{t}\end{bmatrix} = \mathcal{A}\begin{bmatrix}\bu\\ \bw\\ \bw_{t}\end{bmatrix},\label{evol1_nl}\end{equation}
\begin{equation}[\bu(0), \bw(0), \bw_{t}(0)] = [\bu_0, \bw_{0}, \bz_{0}] \in \bH,\label{evol2_nl}\end{equation}
where
\begin{equation}\label{operator_nl}\mathcal{A}\begin{bmatrix}\bu\\ \bw\\ \bw_{t}\end{bmatrix} \equiv \begin{bmatrix} \div(\varepsilon(\bu)) - ((\bu \cdot \nabla)\bu + G_{1}\bu + G_{2}([\bu, \bw]) \\ \bw_t \\ \div\sigma(\bw) - \bw 
\end{bmatrix},\end{equation}
where the domain $D(\mathcal{A}) \subset \bH \to \bH$ is specified below, and $\nabla p$ is determined by $[\bu, \bw, \bz] \in D(\mathcal{A})$, with the $\bG_1$ and $\bG_2$ specified by \eqref{G1_map_nl} and \eqref{G2_map_nl}.

\bigskip

\noindent Before stating $D(\mathcal{A})$ explicitly, we first prove some preliminaries.

\bigskip

\begin{mylemma}
\label{lemma1_nl}
    Suppose $\bv$ is in $\bV \subset \bH^{1}(\Omega_f)$, $\pi$ is in $L^{2}(\Omega_f)$, and $\div(\varepsilon(\bv)) - \nabla \pi - (\bv \cdot \nabla)\bv \equiv \bF \in \bL^{2}(\Omega_f)$. Then we have that $\varepsilon(\bv) \cdot \nu - \pi \nu -\frac12 (\bv \cdot \nu)\bv \in \bH^{-1/2}(\partial\Omega_f)$ (hence also $\varepsilon(\bv) \cdot \nu - \pi \nu \in \bH^{-1/2}(\partial\Omega_f)$), with the following boundary trace estimate:
\begin{equation}\| \varepsilon(\bv) \cdot \nu - \pi \nu - \frac{1}{2}(\bv \cdot \nu)\bv \|_{-1/2, \partial\Omega_f} \, \leq C (\|\bv\|_{1, \Omega_f} + \|\pi\|_{0, 
\Omega_f} + \|\bF\|_{0, \Omega_f} + \|\bv\|_{0, \Omega_f}^2.\end{equation}
\end{mylemma}

\bigskip

\noindent \textit{Proof.} Since the (Dirichlet) Sobolev trace map
$$\gamma_0 \in \mathcal{L}(\bH^{1}(\Omega_f), \bH^{1/2}(\partial\Omega_f) )$$
for a general Lipschitz boundary $\partial\Omega$ is surjective, where $\gamma_{0}(\widetilde{\bv}) = \widetilde{\bv}|_{\partial\Omega_f}$ the pointwise restrictions for $\widetilde{\bv} \in \bC^{\infty}(\overline{\Omega_f})$, then there exists a continuous right inverse $\gamma_{0}^{+} \in \mathcal{L}(\bH^{1/2}(\partial\Omega_f), \bH^{1}(\Omega_f) )$. (See e.g., Theorem 3.38, p. 102 of \cite{mclean2000strongly}.) That is, $\gamma_0 \gamma_0^{+}(\widetilde{\bg}) = \widetilde{\bg}$ for all $\widetilde{\bg} \in \bH^{1/2}(\partial\Omega_f)$. We recall that by Lemma 3.4 of \cite{barbu2007existence}, we have in general that \[|((\bomega \cdot \nabla)\bpsi, \bvarphi)| \leq C |\bomega|_{r_1}|\bpsi|_{r_2 + 1}|\bvarphi|_{r_3};\quad \langle|(\bomega \cdot \nu) \bpsi, \bvarphi\rangle| \leq C |\bomega|_{s_1} |\bpsi|_{s_2} |\bvarphi|_{s_3}\] for $\bomega \in \bV, \bpsi, \bvarphi \in \bH^{1}(\Omega)$, $r_1, r_2, r_3 \geq 0$, $r_1 + r_2 + r_3 \geq \frac{n}{2}$ if $r_{i} \neq \frac{n}{2}$ for $i = 1, 2, 3$; or $r_1 + r_2 + r_3 > \frac{n}{2}$ if $r_i = n/2$ for some $i = 1, 2, 3$; similarly when $s_1 \geq \frac{1}{2}, s_2, s_3 > \frac{1}{2}, s_1 + s_2 + s_3 \geq \frac{n+2}{2}$. Taking $(r_1, r_2, r_3) = (1, 0, 1)$ and $(s_1, s_2, s_3) = (1, 1, 1)$, we get \[ |b(\bv, \bpsi, \bvarphi)| \leq C \|\bv\|_{1, \Omega_f} \|\bpsi\|_{1, \Omega_f} \|\bvarphi\|_{1, \Omega_f}. \]
We then have via an integration by parts (writing $\gamma_0^+ (\widetilde\bg) = \bvarrho$):
\begin{equation*} \begin{alignedat}{2} \langle \varepsilon(\bv) \cdot \nu - \pi \nu - \frac{1}{2}(\bv \cdot \nu)\bv, \widetilde{\bg} \rangle_{\partial\Omega_f}
&\equiv (\varepsilon(\bv) , \varepsilon(\bvarrho) )_{\Omega_f} - (\pi, \div\bvarrho )_{\Omega_f} + (\bF, \bvarrho)_{\Omega_f} \\&\quad + b(\bv, \bv, \bvarrho) \\
&\leq \|\varepsilon(\bv)\|_{0, \Omega_f} \|\varepsilon(\bvarrho)\|_{0, \Omega_f} + \|\pi\|_{0, \Omega_f}\|\div\bvarrho \|_{0, \Omega_f} + \|\bF\|_{0, \Omega_f} \|\bvarrho\|_{0, \Omega_f}
\\
&\quad + C \|\bv\|_{1, \Omega_f} \|\bv\|_{1, \Omega_f} \|\bvarrho\|_{1, \Omega_f}
\\
&\leq C\|\bv\|_{1, \Omega_f}\|\bvarrho\|_{1, \Omega_f} + \|\pi\|_{0, \Omega_f}\|\bvarrho\|_{1, \Omega_f} + \|\bF\|_{0, \Omega_f} \|\bvarrho\|_{1, \Omega_f}
\\
&\quad + C \|\bv\|_{1, \Omega_f}^2 \|\bvarrho\|_{1, \Omega_f},
\end{alignedat} \end{equation*}
where $\widetilde{\bg} \in \bH^{1/2}(\partial\Omega_f)$. Then:
$$\| \varepsilon(\bv) \cdot \nu - \pi \nu - \frac{1}{2}(\bv \cdot \nu)\bv \|_{-1/2, \partial\Omega_f} + \|\pi\|_{0, \Omega_f} + \|\bF\|_{0, \Omega_f} + \|\bv\|_{0, \Omega_f}^2 ) \|\widetilde{\bg}\|_{1/2, \Omega_f},$$
where we are using the continuity of $\gamma_{0}^{+}$. (Subsequent to this proof, we will hence denote the trace $\gamma_{0}(\bv)$ as $\bv|_{\partial\Omega}$.)
\qed

\subsection{\texorpdfstring{Domain of $\mathcal{A}$}{Domain of A}}
We define the domain of $\mathcal{A} : \bH \to \bH$ to be the subset $D(\mathcal{A})$ composed of all $[\bu_0, \bw_0, \bz_0] \in \bH$ which satisfy the following:

\begin{enumerate}[leftmargin=4em, itemindent=1em, label=(D.\arabic*)]
    \item \hypertarget{domain1_nl}{} $[\bu_0, \bw_0, \bz_0] \in (\bV \cap \bH_f) \times \bH^{1}(\Omega_s) \times \bH^{1}(\Omega_s)$, where $\bV$ is given in \eqref{test_space_nl}. 
    \item \hypertarget{domain2_nl}{} The structural elasticity component $\bw_0$ satisfies $\div(\sigma(\bw_0)) \in \bL^{2}(\Omega_s)$. (Subsequently, a simple energy argument yields that $\sigma(\bw_0) \cdot \nu |_{\Gamma_s}$ is a well-defined element of $\bH^{-1/2}(\Gamma_s)$.)
    \item \hypertarget{domain3_nl}{} The components obey the following relation on the boundary interface $\Gamma_s$:
    \begin{equation*} \begin{alignedat}{2} \bu_0 &=\;&& \bz_0\quad\text{on }\Gamma_s. \end{alignedat} \end{equation*}
    \item \hypertarget{domain4_nl}{} For the given data $[\bu_0, \bw_0, \bz_0]$, there exists a corresponding pressure function $\pi_0 \in L^{2}(\Omega_f)$ such that:
    \begin{enumerate}[leftmargin=4em, label=(D.4.\alph*)]
        \item \hypertarget{domain4a_nl}{} The pair $[\bu_0, \pi_0]$ satisfies:
        \begin{equation} -\div(\varepsilon(\bu_0)) + (\bu_0 \cdot \nabla)\bu_0+ \nabla \pi_0 \equiv f \in \bH_f. \label{generator_a_nl}\end{equation}
        Consequently Lemma~\ref{lemma1_nl} gives:
        \begin{equation}\varepsilon(\bu_0)\cdot\nu - q_{0}\nu -\frac{1}{2}(\bu_0 \cdot \nu)\bu_0 \in \bH^{-1/2}(\partial\Omega_f),\label{generator_a2_nl}\end{equation}
        and $\varepsilon(\bu_0) - \pi_{0}\nu - \frac{1}{2}(\bu_0 \cdot \nu)\bu_0 \in \bH^{-1/2}(\partial\Omega_f)$, where $\pi_0 = q_0 + c_0$, where $\int_{\Omega_f} q_0 \, d\Omega_f = 0$ and $c_0 =$ constant.
        \item \hypertarget{domain4b_nl}{} One has the $\Gamma_s$ boundary interface condition on the components $[\bu_0, \bw_0]$ and associated pressure function $\pi_0$
        \begin{equation}\sigma(\bw_0) \cdot \nu = \varepsilon(\bu_0) \cdot \nu - \pi_{0}\nu - \frac{1}{2}(\bu_0 \cdot \nu)\bu_0.\label{generator_b_nl}\end{equation}
        \end{enumerate}
        We note that the above interface condition~\eqref{generator_b_nl} and the domain criterion (\hyperlink{domain4a_nl}{D.4a}) yields that $\mathcal{F}([\bu_{0},\bw_{0}])\in \bH_{f}$, as required. Indeed, in fact from (\hyperlink{domain4a_nl}{D.4a}) there exists $\pi _{0}\in L^{2}(\Omega_{f})$ such that 
        \begin{equation*}
        \div(\varepsilon (\bu_{0}))-\nabla \pi _{0} - (\bu_0 \cdot \nabla)\bu_0 =\mathbf{f}\text{, say, in }\bH_{f}. \end{equation*} Multiplication of both sides of this equation by $\bv \in \mathbf{V}$, integration and then integration by parts yields 
        \begin{equation*} \begin{alignedat}{2}\left\langle \varepsilon (\bu_{0})\cdot\nu - \pi_0 \nu - \frac{1}{2}(\bu_0 \cdot \nu)\bu_0,\bv \right\rangle _{\Gamma_s}-\left( \varepsilon (\bu_{0}),\varepsilon (\bv )\right) _{\Omega _{f}} - b(\bu, \bu, \bv)\\=\left( \mathbf{f},\bv  \right) _{\Omega _{f}}. \end{alignedat} \end{equation*}
        Then by means of the matching fluxes BC between elastic components in \eqref{generator_b_nl}, this relation then becomes 
        \begin{equation*}
        \left\langle \mathcal{F}([\bu_{0},\bw_{0}]),\bv \right\rangle =\left( \mathbf{f},\bv \right) _{\Omega _{f}} \text{, for all }\bv \in \bV\text{,} \end{equation*}
        where $\mathcal{F}$ is as given in \eqref{F_equation_nl}. Since $\bV$ is dense in $\mathbf{H}_{f}$, we then obtain the conclusion that $\mathcal{F}([\bu_{0},\bw_{0}])\in \mathbf{H}_{f}$, as required. Thus, $q_{0}\in \hat{L}^{2}(\Omega )$ of~\eqref{generator_a2_nl} is necessarily given by
        \begin{equation*} q_{0}=\mathcal{L}(\mathcal{P} [ \div(\varepsilon(\bu_0)) - (\bu_0 \cdot \nabla)\bu_0]) -\mathcal{L}(\mathcal{PF}([\bu_{0},\bw_{0}])).\end{equation*}
        Subsequently, the constant component of the pressure in~\eqref{generator_a2_nl} is recovered via the matching fluxes boundary condition in \eqref{generator_b_nl}:\begin{equation*}
        c_0 \equiv \left[ \varepsilon (\bu_0)\cdot \nu-q_{0} \nu \, - \frac{1}{2}(\bu_0 \cdot \nu)\bu_0 - \sigma (\bw_0) \cdot \nu \,\right]_{\Gamma_s} \cdot \nu.\end{equation*}
        We note that computation of the constant $c_0$ uses relations \eqref{generator_a2_nl} and \eqref{generator_b_nl}. 
\end{enumerate}

\subsection{Truncated PDE system and semigroup}
\label{truncation_section}

To avoid the problem that the operator $\mathcal{A}$ is not dissipative (and so does not generate a nonlinear semigroup on $\bH$), we apply a truncation argument, as we undertaken in \cite{barbu2007existence}, but the particular truncation operator is in the spirit of \cite{yoshida1984nonlinear}. Specifically for the original nonlinear terms $\bB_{1}(\bu) \equiv (\bu \cdot \nabla)\bu$ and $\bB_{2}(\bu) \equiv \frac{1}{2}(\bu \cdot \nu)\bu$, and for $\bB_{i}$ for $i = 1, 2$, we will define truncated versions of these operators for $m=1, 2, ...$ and eventually pass to the limit.

\subsubsection{Truncation: Construction }
\label{duality_operator}
In our FSI truncation technique, the invocation of the Stokes operator is not applicable in the present situation, as it was in \cite{yoshida1984nonlinear}, because of the boundary interfacial coupling. Instead, we will adopt the following operator-theoretic approach (see \cite{lions1972nhbvp} and \cite{sell2002dynamics}) suppose that $\bZ_1$ and $\bZ_2$ are two separable Hilbert spaces, where $\bZ_1$ is dense in $\bZ_2$ with continuous injection. Therewith; we have the existence of a ``form operator'' $\Lambda$ which is self-adjoint, positive and unbounded in $\bZ_2$, the norm in $\bZ_1$ being equivalent to the graph norm:
\begin{equation}
    \left( \|\mathfrak u\|_{\bZ_2}^2 + \|\Lambda^{1/2} \mathfrak u\|_{\bZ_2}^{2} \right)^{1/2},
    \qquad \mathfrak u \in D(\Lambda^{1/2})=\bZ_1.
    \label{eq:graph-norm-lambda}
\end{equation}
Here, the domain $D(\Lambda)$ is defined as the set of all $\mathfrak u$'s such that the antilinear form $\mathfrak v \mapsto (\mathfrak u,\mathfrak v)_{\bZ_1}$ for all $\mathfrak v \in \bZ_1$ is continuous in the topology induced by $\bZ_2$. That is, for given $\mathfrak{u} \in D(\Lambda)$, there exists $C^{*}_{u}$ such that 
\begin{equation}
    |(\mathfrak{u}, \mathfrak{v})_{\bZ_1}| \leq C^{*}_{u} \|\mathfrak{v}\|_{\bZ_2},
    \qquad \textrm{for all } \mathfrak{v} \in \bZ_2.
    \label{eq:cts-form-S}
\end{equation}
Then we have
\begin{equation}
    (\Lambda\mathfrak u,\mathfrak v)_{\bZ_2} = (\mathfrak u,\mathfrak v)_{\bZ_1},
    \label{eq:duality-operator-S}
\end{equation}
which defines $\Lambda$ as an unbounded operator in $\bZ_2$, with domain $D(\Lambda)$. $\Lambda$ is self-adjoint with dense domain $D(\Lambda)$ and moreover positive definite (see \cite{lions1972nhbvp} and \cite{sell2002dynamics}). As such, it has well-defined fractional powers (see \cite{lasiecka2009riccati} for a related construction).

In what follows, we will define
\begin{equation}\label{duality_setup}\bZ_1 = \bH^{1}(\Omega_f); \quad \bZ_2 =  \bL^{2}(\Omega_f).\end{equation}
(We note this setup allows defining $\bZ_1 = \bSigma$ and $\bZ_2 = \bL^{2}(\Omega_f)$, or variations of this, such as $\bZ_1 = \bV$ and $\bZ_2 = \bH_f$; in the latter case, we replace $\Lambda^{\gamma}\bu$ below with $\Lambda^{\gamma}Q\bu$ with $Q : \bSigma \to \bV$ the orthogonal projection.)
For the definition of truncation based upon on $\Lambda$, we first choose a Lipschitz cutoff function $\psi_m:[0,\infty)\to[0,1]$ for $m = 1, 2, ...$ such that
\begin{equation}\label{eq:psi_definition}
  \psi_m(r)=
  \begin{cases}
  1, & 0\le r\le m/2,\\[1mm]
  2-2r/m, & m/2<r<m,\\[1mm]
  0, & r\ge m.
  \end{cases}
\end{equation}
Then
\begin{equation}\label{eq:psi_lipschitz}
  |\psi_m(r)-\psi_m(s)|\le \frac{2}{m}|r-s|,
\end{equation}
and we can define the truncation as:
\begin{equation}\label{eq:Psi_definition}
  \Psi_m(\bu):=\psi_m(\|\Lambda^\gamma \bu\|_{\bZ_2}),
  \qquad \bu\in D(\Lambda^{\gamma}).
\end{equation}
We note $\Sigma \subset D(\Lambda^{\gamma}) \hookrightarrow  \bH^{2\gamma}(\Omega_f)$ for $\gamma < 1/2$, see \cite{lions1972nhbvp}. We choose $\gamma = 3/8$ for simplicity (corresponding to $\bH^{3/4}$ regularity), but we note that $3/8 \leq \gamma < 1/2$ for dimension $n = 3$ and $1/4 < \gamma < 1/2$ for $n = 2$ also suffices for subsequent results (for more details see Section~\ref{truncated_adjustments} for maximality and Appendix~\ref{appendix:dissip_bound} for dissipativity conditions). Note that by our definition for $\Lambda, \gamma = 1/2$ corresponds to $\bH^1$ regularity of the input.

We also introduce a simplification of notation: we define for $\bB_{1}(\bu) = (\bu \cdot \nabla)\bu$ and $\bB_{2}(\bu) = \frac{1}{2}(\bu \cdot \nu)\bu$. (And so $b(\bu; \bu, \varphi) = (\bB_{1}(\bu), \bvarphi)_{\Omega_f} - \langle \bB_{2}(\bu), \bvarphi\rangle_{\Gamma_s}$, for all $\varphi \in \bV$.) Subsequently, for $\bB_{i}$ for $i = 1, 2$, we define the truncated operators for $m>0$ as follows:
\begin{equation}\label{eq:Bn_definition}
  \bB_{im}(\bu)
  =
  \Psi_m\!\left(\bu\right)\bB_{i}(\bu).
\end{equation}
We note $\bB_{1m}$ is the truncation applied to the advection term, and similarly we define $\bB_{2m}$ for the truncation applied to the nonlinear boundary term. For strong solutions the domain is defined with $\bB_{1m}$ and $\bB_{2n}$ so that $\mathcal{A}_{m}\bY \in \bH$ for all $\bY \in D(\mathcal{A}_{m})$. 

We now specify the associated truncated terms for the variational form of the PDE, which will be used in Appendix~\ref{appendix:dissipativity_proof} in the proof for dissipativity (which coincides with the proof in \cite{barbu2007existence}). We have $\bB_1, \bB_2 : \bV \to \bV'$ with $(\bB_{1}(\bv_2), \bv_1) \equiv ((\bv_2 \cdot \nabla)\bv_2, \bv_1)_{\Omega_f}$ and $(\bB_{2}(\bv_2), \bv_1) \equiv \frac{1}{2}\langle(\bv_2 \cdot \nu)\bv_2, \bv_1\rangle_{\Gamma_s}$, and also $(\bB(\bv_2), \bv_1) \equiv b(\bv_2; \bv_2, \bv_1)$ for all $\bv_1, \bv_2 \in \bV$ and note $\bB = \bB_{1} - \bB_{2}$. The truncated operators $\bB_{im} : \bV \to \bV'$ are similarly defined as $(\bB_{im}(\bv_2), \bv_1) \equiv \Psi_{m}(\bv_2)(\bB_{i}(\bv_2), \bv_1)$. In particular for the truncated terms, $\bB_m = \bB_{1m} - \bB_{2m}$ is locally Lipschitz from $\bV$ to $\bV'$ (see Lemma 3.5 in \cite{barbu2007existence}). This coincides with a special case of the truncated trilinear form with $\bomega = \bpsi \in \bV$, whereas the extension over $\bSigma$ is:
\begin{equation}\label{eq:bM_definition}
  b_m(\bomega;\bpsi,\bvarphi)\equiv\Psi_m(\bomega)b(\bomega;\bpsi,\bvarphi),
  \qquad \bomega, \bpsi, \bvarphi\in \bSigma,
\end{equation}
where the input from the larger space $\bSigma$ will be used in the proof of maximality in Section \ref{maximality_proof_nl}. The associated diagonal nonlinear map $\bB_m:\bV\to \bV'$ is defined as $\langle \bB_m(\bv_2),\bv_1\rangle \equiv b_m(\bv_2;\bv_2,\bv_1)$, for all $\bv_1, \bv_2 \in \bV$. We note that the truncated trilinear form is comparable to $\bB_m$ in \cite{barbu2007existence} and shares the key property (see \cite{barbu2007existence}, Thm 3.2 and Lemma 3.5: for every
$\varepsilon>0$, there is $C_{\varepsilon,m}>0$ such that
\begin{equation}\label{eq:Bn_estimate}
  \left|
  \left\langle \bB_m(\bv_1)-\bB_m(\bv_2),\bv_1-\bv_2\right\rangle
  \right|
  \le
  \varepsilon \|\bv_1-\bv_2\|_{1,\Omega_f}^2
  +
  C_{\varepsilon,m}\|\bv_1-\bv_2\|_{0,\Omega_f}^2,
\end{equation}
for all $\bv_1,\bv_2\in \bV$.
Note that \cite{barbu2007existence} also differs from our truncation in regularity; the former corresponds to $\gamma = 1/2$ instead of $3/8$, which is not suitable for our maximality proof and the required sequential semi-continuous property (the $\bH^1$ norm is only weakly lower semicontinuous).

\bigskip

\noindent \textbf{Remark.} We also note that it is possible to define another version of the truncation using fractional Sobolev spaces, which also suffices (using the eventual compact embedding $\bSigma\hookrightarrow \widetilde\bZ_0$. (For the rest of our results however, we adopt the earlier formulation, motivated by the way that the form operator allows a priori estimates via fractional powers as in \cite{yoshida1984nonlinear}.)

We define the intermediate space $\widetilde\bZ_0:=\bH^{3/4}(\Omega_f)$, with respect to $\bSigma$. Let $\chi_m:[0,\infty)\to[0,1]$ be a Lipschitz cutoff such that
\begin{equation}\label{eq:chi_def}
  \chi_m(r)=1 \quad (0\le r\le m),
  \qquad
  \chi_m(r)=0 \quad (r\ge 2m),
\end{equation}
and
\begin{equation}\label{eq:chi_lip}
  |\chi_m(r)-\chi_m(s)|\le \frac{C_\chi}{m}|r-s|,
  \qquad r,s\ge0.
\end{equation}
Then define the truncation as $\Psi_{m}(\bvarphi) = \chi_{m}(\|\bvarphi\|_{\widetilde \bZ_0})$ for any $\bvarphi \in \bSigma$, and we define the corresponding truncated trilinear form $b : \bSigma\times \bSigma \times \bSigma \to \mathbb{R}$ by
\begin{equation}\label{eq:bn_trilinear}
  b_m(\bomega;\bpsi,\bvarphi)
  \equiv
  \chi_m(\|\bomega\|_{\widetilde \bZ_0})b(\bomega;\bpsi,\bvarphi)
  \qquad \forall \bomega, \bpsi, \bvarphi \in \bSigma.
\end{equation}

\subsubsection{Truncated PDE formulation}

We have that this truncated operator corresponds with the truncated PDE model:
\begingroup
  \setlength{\jot}{2pt}
  \begin{subequations}
  \begin{alignat}{2}
    \bu_{mt} - \div(\varepsilon(\bu_m)) + \bB_{1m}(\bu_m) + \nabla p_m = 0,
    &&\quad \text{in }\Omega_f\times(0,T),
      \label{eq:truncatedf1}\\
    \div(\bu_m) = 0,
    &&\quad \text{in }\Omega_f\times(0,T),
      \label{eq:truncatedf2}\\
    \bw_{mtt} - \div(\sigma(\bw_m))+ \bw_m = 0,
    &&\quad \text{in }\Omega_s\times(0,T),
      \label{eq:truncatedf3}\\
    \bu_m = 0,
    &&\quad \text{in }\Gamma_f\times(0,T),
      \label{eq:truncatedf4}\\
    \bw_{mt} = \bu_m,
    &&\quad \text{on }\Gamma_s\times(0,T),
      \label{eq:truncatedf5}\\
    \sigma(\bw_m)\cdot\nu = \varepsilon(\bu_m)\cdot\nu - p_{m}\,\nu - \bB_{2m}(\bu_m),
    &&\quad \text{on }\Gamma_s\times(0,T),
      \label{eq:truncatedf6}\\
    [\bu_{m}(0, \cdot), \bw_{m}(0, \cdot), \bw_{mt}(0, \cdot)] = [\bu_{m0}, \bw_{m0}, \bz_{m0}],
    &&\quad \text{in }\bH.
      \label{eq:truncatedf7}
  \end{alignat}
  \end{subequations}
\endgroup

With respect to this truncated PDE model, we define a truncated $\mathcal{A}_m$ where
\begin{equation}\label{truncatedPDE}\mathcal{A}_{m}\begin{bmatrix}\bu\\ \bw\\ \bw_{t}\end{bmatrix} = \begin{bmatrix}\div\varepsilon(\bu) - \bB_{1m}(\bu) + \bG_{1m}\bu + \bG_{2m}([\bu, \bw]) \\ \bw_{t} \\ \div\sigma(\bw) - \bw \end{bmatrix},\end{equation}
where
\begin{equation}
\begin{split}
     \langle \mathcal{F}_{m}([\bu, \bw]), \bv \rangle &\equiv -(\varepsilon(\bu), \varepsilon(\bv))_{\Omega_f} + \langle \sigma(\bw) \cdot\nu, \bv\rangle_{\Gamma_s} -(\bB_{m}(\bu), \bv)
    \quad \text{for all }\bv \in \bV,
    \label{F_trun_equation_nl}
\end{split}
\end{equation}
\begin{equation}
    \bG_{1m}(\bu) \equiv -\nabla \mathcal{L}(\mathcal{P}[ \div(\varepsilon(\bu)) - \bB_{1m}(\bu)]),
\label{G1_trun_map_nl}
\end{equation}
\begin{equation}
    \bG_{2m}([\bu, \bw]) \equiv \nabla \mathcal{L} ( \mathcal{P}  \mathcal{F}_{m}([\bu, \bw])),
\label{G2_trun_map_nl}
\end{equation}
with the truncation on the boundary coupling $\sigma(\bw) \cdot \nu = \varepsilon(\bu)\cdot\nu - p\nu - \bB_{2m}(\bu)$ on $\Gamma_s$ for $\mathcal{D}(\mathcal{A}_{m})$. In turn, we also define the domains $D(\mathcal{A}_{m})$ in a similar manner, for each truncated operator $\mathcal{A}_{m}$. These will be denoted (D'.1)--(D'.4). We also note that Lemma \ref{lemma1_nl} holds, with the same proof, upon replacing $(\bv \cdot \nabla)\bv$ and $\frac{1}{2}(\bv \cdot \nu)\bv$ by $\bB_{1m}(\bv)$ and $\bB_{2m}(\bv)$, respectively, since $0 \leq \Psi_{m}(\bv) \leq 1$ (see Section \ref{duality_operator}). In particular, the constant in the corresponding trace estimate can be chosen independently of $m$.

We note that this formulation coincides (in the special case that we have $\bH^{-1/2}$ regularity of transmission terms) with the truncated solutions that were defined in \cite{barbu2007existence} where the operator $\mathcal{A}_{L}$ was defined using the weak form of the time-varying (and static) PDE without the pressure term.

\subsection{\texorpdfstring{Nonlinear semigroup generation for truncated system \eqref{truncatedPDE}}{Nonlinear semigroup generation}}
For the fluid--structure model that is defined in \eqref{eq:truncatedf1}--\eqref{eq:truncatedf7} and (D'.1)--(D'.4), we have semigroup generation for the associated operator $\mathcal{A}_m$ and domain defined in $D(\mathcal{A}_m)$:

\begin{mytheorem}\label{truncated_wellposedness} Let the FSI geometry be bounded Lipschitz over $\Omega_f$ and $\Omega_s$, and with reference to the model \eqref{eq:truncatedf1}--\eqref{eq:truncatedf7}, define the associated $\mathcal{A}$ in \eqref{truncatedPDE} with appropriate domain $D(\mathcal{A})$ specified in (\hyperlink{domain1_nl}{D.1})--(\hyperlink{domain4_nl}{D.4}), using the method of pressure elimination specified in Section \ref{newmethod_nl}. Then we have the following:
\begin{enumerate}[label=(\roman*)]
\item The operator $\mathcal{A}_m : D(\mathcal{A}_m) \subset \bH \to \bH$ generates a nonlinear quasi-contraction semigroup $S_{m}(t)$ on $\bH$. Thus, given $[\bu_{0}, \bw_{0}, \bz_{0} ] \in \bH$, the solution $[\bu_m, \bw_m, \bw_{mt} ] \in C([0, T]; \bH)$ of \eqref{eq:truncatedf1}--\eqref{eq:truncatedf7}  is given by:
$$[\bu_{m}(t), \bw_{m}(t), \bw_{mt}(t)] = S_{m}(t) [\bu_{0}, \bw_{0},\bz_0].$$
Moreover, the fluid component has the additional regularity
\begin{equation} \bu_{m} \in L^{2}(0, T; \bH^{1}(\Omega_f)).\label{extra_regularity_nl}\end{equation}

\item If $\bY_m = [\bu_0, \bw_0, \bz_0 ] \in D(\mathcal{A}_m)$, then the solution of \eqref{eq:truncatedf1}--\eqref{eq:truncatedf7}  is such that $[\bw_m, \bw_{mt}, \bu_m] \in D(\mathcal{A}_m), p_m \in L^{2}(\Omega_f)$ for $t \in [0, T]$, with pressure $p_{m}(t)$ given by:
\begin{equation}
\begin{aligned}
p_m &= q_{m} + c_{m}, \\
&\quad \text{where } \begin{aligned}[t]
    q_{m} &= \mathcal{L}(\mathcal{P} [ \div(\varepsilon(\bu_{m})) - \bB_{1m}(\bu_{m})]) - \mathcal{L}(\mathcal{P} [\mathcal{F}_{m}([\bu_{m}, \bw_{m}])]), \\
    c_{m} &\equiv \left[ \varepsilon (\bu_{m})\cdot \nu-q_{m} \nu \, - \bB_{2m}(\bu_m) - \sigma (\bw_m) \cdot \nu \,\right]_{\Gamma_s} \cdot \nu.
\end{aligned}
\end{aligned}
\end{equation}

\end{enumerate}

\end{mytheorem}

The proof for the above theorem follows from showing the properties of $\omega_m$-dissipativity of $\mathcal{A}_{m}$ and the maximality property of the associated resolvent system. Together, these imply that $\omega_{m}I - \mathcal{A}_m$ is $m$-accretive. For details, see Appendix~\ref{appendix:dissipativity_proof} and Section~\ref{maximality_proof_nl}. (Our proof of dissipativity is identical to the one in \cite{barbu2007existence} and for completeness, we include this proof in \ref{appendix:dissipativity_proof}.) Our proof of maximality is novel and involves a nonstandard use of a nonlinear version of the classical Babu\v{s}ka--Brezzi Theorem instead of maximal monotone operator theory, which also results in a number of advantages for numerical computation, especially that the space of test functions $\bSigma$ for the static nonlinear operator need not be divergence-free. We note that the proof also enabled by the new definition of both $\mathcal{A}_m$ in \eqref{truncatedPDE} and $D(\mathcal{A}_m)$ that was made possible by the new pressure elimination method. The proof of the extra regularity \eqref{extra_regularity_nl} follows by standard energy methods applied to the system \eqref{eq:truncatedf1}--\eqref{eq:truncatedf7} , via multiplying the fluid component by $\bu$, the elastic equation by $\bw_{t}$ and integrating in time and space. 

\par Then just as in the linear case, application of boundary coupling condition ~\eqref{eq:truncatedf6}  and trace theorem gives the corresponding additional regularity:

\begin{mycorollary}
Given $[\bu_0, \bw_0, \bz_0 ] \in \bH$, the mechanical velocity component of the solution $[\bu_{m}, \bw_{m}, \bw_{mt}]$ to \eqref{eq:truncatedf1}--\eqref{eq:truncatedf7}  satisfies \begin{equation}\bw_{mt}|_{\Gamma_s} \in L^{2}(0, T; \bH^{1/2}(\Gamma_s)).\end{equation}
\end{mycorollary}

\section{\texorpdfstring{Proof of maximality for \eqref{truncatedPDE} and \eqref{operator_nl}}{Proof of maximality}}
\label{maximality_proof_nl}

In the following, we state the main maximality property of the generator $\mathcal{A}$. For simplicity of presentation, we give the proof for $\mathcal{A}$, with minor adjustments for the truncated operator $\mathcal{A}_m$ in Section~\ref{truncated_adjustments}.

\begin{mytheorem}[Maximality of the resolvent system]
The operator $\mathcal{A} : D(\mathcal{A}) \subseteq \bH \to \bH$ has the maximality property. Namely for any data $[\bu^{*}, \bw^{*}, \bz^{*}] \in \bH$, we have  existence of the solution $[\bu, \bw, \bz] \in D(\mathcal{A})$ of the equation
\begin{equation}
(\lambda I - \mathcal{A})\begin{bmatrix}\bu\\ \bw\\ \bz\end{bmatrix} = \begin{bmatrix}\bu^{*}\\ \bw^{*}\\ \bz^{*}\end{bmatrix},
\end{equation}
where $\mathcal{A}$ is defined as in~\eqref{operator_nl} and (\hyperlink{domain1_nl}{D.1})--(\hyperlink{domain4_nl}{D.4}), and also uniqueness given a small data assumption. The same maximality result holds for $\lambda I - \mathcal{A}_m$, with uniqueness if $\lambda > \omega_m$ for the dissipation parameter $\omega_m$.
\end{mytheorem}

The proof will be presented in the following subsections.

\subsection{Nonlinear mixed variational theorem }

We will make use of a nonlinear version of the classical Babu\v{s}ka--Brezzi Theorem, which we recall here (see \cite{girault1986fem}).

\begin{mytheorem}[Girault and Raviart]
\label{nonlinear_infsup_theorem}
Let $\bX$ and $M$ be two (real) Hilbert spaces normed by $\|\cdot\|_{\bX}$ and $\|\cdot\|_{M}$, respectively.
Let $b(\cdot,\cdot)$ be a bilinear continuous form from $\bX\times M$ to $\mathbb{R}$, and let
$a(\cdot;\cdot,\cdot):\bX\times \bX\times \bX\to\mathbb{R}$ be such that, for any fixed $\hat\bomega \in \bX$, the mapping $(\hat\bpsi,\hat\bphi)\mapsto a(\hat\bomega;\hat\bpsi,\hat\bphi)$ is a bilinear continuous form on $\bX\times \bX$.
Define $A(\hat\bomega)\in\mathcal{L}(\bX;\bX')$ for $\hat\bomega\in \bX$ and $B\in\mathcal{L}(\bX;M')$ by
\begin{equation}
\begin{alignedat}{2}
\langle A(\hat\bomega)\hat\bpsi,\, \hat\bphi\rangle &= a(\hat\bomega;\hat\bpsi,\hat\bphi), &\qquad& \forall\, \hat\bpsi,\hat\bphi\in \bX,\\
\langle B\hat\bphi,\, \mu\rangle  &= b(\hat\bphi,\mu), && \forall\, \hat\bphi\in \bX,\ \forall\, \mu\in M.
\end{alignedat}
\end{equation}

\noindent Suppose we have (where $\hat\bV := \ker{B}$):

\begin{enumerate}
\item[(i)] (Uniform $\hat\bV$-ellipticity) There exists a constant $\alpha>0$ such that
\begin{equation}
a(\hat\bomega;\hat\bphi,\hat\bphi) \ge  \alpha\,\|\hat\bphi\|_{\bX}^{2} \qquad \forall\, \hat\bphi,\hat\bomega\in \hat\bV.
\end{equation}

\item[(ii)] (Sequential weak continuity) The space $\hat\bV$ is separable and, for all $\hat\bphi\in \hat\bV$, the mapping
\[
\hat\bpsi \mapsto a(\hat\bpsi;\hat\bpsi,\hat\bphi)
\]
is sequentially weakly continuous in $\hat\bV$, i.e., $\hat\bpsi_m \rightharpoonup \hat\bpsi$ in $\hat\bV$ implies
\begin{equation}
a(\hat\bpsi_m;\hat\bpsi_m,\hat\bphi) \to  a(\hat\bpsi;\hat\bpsi,\hat\bphi) \qquad \forall\, \hat\bphi\in \hat\bV.
\end{equation}

\item[(iii)] (Local Lipschitz continuity of $\mathcal{P}_{\bX} A(\cdot)$ on $\hat\bV$) There exists a continuous, monotonically increasing function $L:\mathbb{R}_{+}\to\mathbb{R}_{+}$ such that for all $\delta>0$,
\begin{equation}
\begin{alignedat}{2}
\bigl|a(\hat\bomega_{1};\hat\bpsi,\hat\bphi)-a(\hat\bomega_{2};\hat\bpsi,\hat\bphi)\bigr|
&\le L(\delta)\,\|\hat\bpsi\|_{\bX}\,\|\hat\bphi\|_{\bX}\,\|\hat\bomega_{1}-\hat\bomega_{2}\|_{\bX}\\
&& \forall\, \hat\bpsi,\hat\bphi\in \hat\bV,\ \forall\, \hat\bomega_{1},\hat\bomega_{2}\in \mathbf{\hat S}_{\delta},
\end{alignedat}
\end{equation}
where $\mathcal{P}_{\bX} \in \mathcal{L}(\bX'; \hat\bV')$ is the projection with $\langle\mathcal{P}_{\bX} \ell, \hat\bphi \rangle = \langle \ell, \hat\bphi \rangle$ for all $\hat\bphi \in \hat\bV$ and
\begin{equation}
\mathbf{\hat S}_{\delta}:=\{\, \hat\bomega\in \hat\bV:\ \|\hat\bomega\|_{\bX}\le \delta \,\}.
\end{equation}

\item[(iv)] (Size condition on the Lipschitz constant and parameters)
\begin{equation}
\frac{\|\mathcal{P}_{\bX} \ell\|_{\hat\bV'}}{\alpha^{2}}\,
L  \left(\frac{\|\mathcal{P}_{\bX} \ell\|_{\hat\bV'}}{\alpha}\right) < 1.
\end{equation}

\item[(v)] (Inf–sup condition for $b$)
\begin{equation}
\inf_{\mu\in M}\ \sup_{\hat\bphi\in \bX}\ 
\frac{b(\hat\bphi,\mu)}{\|\hat\bphi\|_{\bX}\,\|\mu\|_{M}}
 \ge  \beta > 0.
\end{equation}
\end{enumerate}

\noindent Then, for any $\ell\in \bX'$, there exists a unique pair $[\hat \bomega,\hat \pi]\in \bX\times M$ (with (i)-(ii) and (v) sufficient for existence of the pair) solving
\begin{equation}
\begin{alignedat}{2}
a(\hat\bomega;\hat\bomega,\hat\bvarphi) + b(\hat\bvarphi,\hat\pi) &= \langle \ell, \hat\bvarphi\rangle, &\qquad& \forall\, \hat\bvarphi\in \bX,\\
b(\hat\bomega,\mu) &= 0, && \forall\, \mu\in M.
\end{alignedat}
\end{equation}
\end{mytheorem}

\subsection{Express the structural variable $\bw$ in terms of the fluid $\bu$}

The desired claim is that for sufficiently large $\lambda > 0$, $\Range(\lambda I - \mathcal{A}) = \bH$. Take any $[\bu^{*}, \bw^{*}, \bz^{*}] \in \bH$, a solution $[\bu, \bw, \bz] \in D(\mathcal{A})$ of the equation
\begin{equation}(\lambda I - \mathcal{A})\begin{bmatrix}\bu\\ \bw\\ \bz\end{bmatrix} = \begin{bmatrix}\bu^{*}\\ \bw^{*}\\ \bz^{*}\end{bmatrix},\label{resolvent_nl}\end{equation}
where $\mathcal{A}$ is as defined previously. Componentwise we have:
\begingroup
  \setlength{\jot}{2pt}
  \begin{subequations}
  \begin{align}
    [\,\bu,\bw,\bz\,] \in \Bigl(\bH^1(\Omega_f) \cap \mathcal \bH_f\Bigr)
        \times \bH^1(\Omega_s) \times \bH^1(\Omega_s),
      \label{eq:uvwf_nl}\\
    \lambda\,\bu - \div(\varepsilon(\bu)) + (\bu  \cdot  \nabla)\bu + \nabla \pi = \bu^*
      &\quad \text{in }\mathcal \bH_f,
      \label{eq:fluideq_nl}\\
    \lambda\,\bw - \bz = \bw^*
      &\quad \text{in }\bH^1(\Omega_s),
      \label{eq:wz_nl}\\
    \lambda\,\bz - \div(\sigma(\bw)) + \bw = \bz^*
      &\quad \text{in }\bL^2(\Omega_s).
      \label{eq:zz_nl}
  \end{align}
  \end{subequations}
\endgroup
Then since $[\bu, \bw, \bz] \in D(\mathcal{A})$, we have the additional relations:
\begingroup
  \setlength{\jot}{2pt}
  \begin{subequations}
  \begin{align}
    \bu\bigl|_{\Gamma_f} = 0
      &\quad \text{on }\Gamma_f,
      \label{eq:bc1_nl}\\
    \bu\bigl|_{\Gamma_s} = \bz|_{\Gamma_s}
      &\quad \text{on }\Gamma_s,
      \label{eq:bc2_nl}\\
    \sigma(\bw)\cdot\nu = \varepsilon(\bu)\cdot\nu - \pi\,\nu - \tfrac12\,(\bu  \cdot  \nu)\,\bu
      &\quad \text{on }\Gamma_s,
      \label{eq:bc3_nl}\\
    \div(\bu) = 0
      &\quad \text{a.e.\ in }\Omega_f,
      \label{eq:bc4_nl}
  \end{align}
  \end{subequations}
\endgroup
where the equality for the boundary coupling is taken to be in $\bH^{-1/2}(\Gamma_s)$.

The first stage is to express the structural term  $\bw$ in terms of the fluid $\bu$, using operators $D_{\lambda}$ and $\mathcal{L}_{\lambda}$.
To this end, we multiply the first structure equation~\eqref{eq:wz_nl} by $\lambda$ to get $\lambda^{2}\bw - \lambda \bz = \lambda \bw^{*}$, and then application of the second structure equation~\eqref{eq:zz_nl} gets $\lambda^{2}\bw - \div\sigma(\bw) +\bw = \lambda \bw^{*} + \bz^{*}$. Then using $\bw_{t} = \bu$ on $\Gamma_s$ or equivalently $\bz|_{\Gamma_s} = \bu|_{\Gamma_s}$ as in \eqref{eq:bc2_nl}, and apply the first structure equation \eqref{eq:wz_nl} to get $\lambda \bw - \bw^{*} = \bu|_{\Gamma_s}$. Then in total we have the system:
\begin{equation}
\begin{cases}
\displaystyle
\lambda^2\,\bw  - \div(\sigma(\bw)) + \bw
   = \lambda\,\bw^*  +  \bz^*,
  & \text{in }\Omega_s,\\[1ex]
\displaystyle
\bw  = \frac{1}{\lambda}\,\bigl(\bu + \bw^*\bigr),
  & \text{on }\Gamma_s.
\end{cases}
\label{structure_bvp_nl}
\end{equation}
We can then express the solution $\bw$ to this system in terms of the fluid term $\bu$. First define $D_{\lambda} : \bL^{2}(\Gamma_s) \to \bL^{2}(\Omega_s)$ as follows: $\bg = D_{\lambda}(\bh)$ if and only if $\bg$ solves the homogeneous elliptic problem:

\begin{equation}
\begin{cases}
\displaystyle
\lambda^2 \bg - \div\sigma(\bg) + \bg
   =0,
  & \text{in }\Omega_s,\\[1ex]
\displaystyle
\bg|_{\Gamma_s}  = \bh,
  & \text{on }\Gamma_s.
\end{cases}
\end{equation}
and by Lax--Milgram, $D_{\lambda} \in \mathcal{L}(\bH^{1/2}(\Gamma_s), \bH^{1}(\Omega_s))$ for a general Lipschitz domain. Secondly, we define $\mathcal{L}_{\lambda} : D(\mathcal{L}_{\lambda}) \to \bL^{2}(\Omega_s)$ by:
\begin{equation}\mathcal{L}_{\lambda}\bw := \lambda^{2}\bw - \div\sigma(\bw) + \bw,\end{equation}
with $D(\mathcal{L}_{\lambda}) = \{\bw \in \bH_{0}^{1}(\Omega_s) : \div(\sigma(\bw)) \in \bL^{2}(\Omega_s) \}$. Then we have $\mathcal{L}_{\lambda}$ is positive self-adjoint, with bounded inverse on $\bL^{2}(\Omega_s)$. This in turn allows the decomposition $\bw = \bw_h + \bw_p$ just as in the linear case, where we have:
\begin{equation}\bw = \frac{1}{\lambda}D_{\lambda}(\bu|_{\Gamma_s}) + \frac{1}{\lambda}D_{\lambda}(\bw^{*}|_{\Gamma_s}) + \mathcal{L}_{\lambda}^{-1}(\lambda \bw^{*} + \bz^{*}) = \frac{1}{\lambda}D_{\lambda}(\bu|_{\Gamma_s}) + \bw_0,\label{structure_via_fluid_nl}\end{equation}
where \begin{equation}\bw_0 \equiv \frac{1}{\lambda}D_{\lambda}(\bw^{*}|_{\Gamma_s}) + \mathcal{L}_{\lambda}^{-1}(\lambda \bw^{*} + \bz^{*}).\end{equation}
Note that $\bu$ is still unknown so we need to establish $\bu$ along with a pressure term of sufficient regularity.

\subsection{Convert the fluid relations into mixed variational form}

Now we return to the fluid component above, which solves the system:
\begin{equation*}
\begin{alignedat}{2}
\lambda \bu - \div\varepsilon(\bu) + (\bu  \cdot  \nabla)\bu + \nabla \pi
  & = &&
    \bu^*\quad\text{in }\Omega_f,
\end{alignedat}
\end{equation*}
and recall $\bu$ vanishes on $\Gamma_f$ and is divergence-free. First recall the space of fluid test functions~\eqref{test_fcns_nl} $\bSigma = \{ \bvarphi \in \bH^{1}(\Omega_f) : \bvarphi|_{\Gamma_f} = 0 \}$. Just as in the linear case (see \cite{avalos2008maximality}, \cite{avalos_mu_2026}), we multiply the fluid system above by the test function $\bvarphi \in \bSigma$, and we apply (initially formal) manipulations in view of ultimately reaching the mixed variational form~\eqref{mixed_variational_nl}. Rigorous solutions to the mixed variational form, and consequent maximality of the resolvent PDE, is justified in Sections~\ref{maximality_formal_begin}--\ref{maximality_proof_2_nl} after its definition in ~\ref{mixed_variational_nl}. Specifically: we show existence of a solution $[\bu, \pi] \in \bSigma \times L^{2}(\Omega_f)$ and satisfaction of all other domain conditions (including trace regularity) to ultimately recover the existence of $[\bu, \bw, \bz] \in D(\mathcal{A})$, that satisfy the resolvent equation in \eqref{resolvent_nl}. This also holds for the truncated version with $\mathcal{A}_m$.

We have:
\begin{equation}(\lambda \bu, \bvarphi) - (\div \varepsilon(\bu), \bvarphi) + ((\bu \cdot \nabla)\bu, \bvarphi) + (\nabla \pi, \bvarphi) = (\bu^{*}, \bvarphi),\end{equation}
and use of Green's theorem on the term $(\div\varepsilon(\bu), \bvarphi)$ reduces derivatives and brings in the duality pairing at the boundary:
\begin{equation}-(\div\varepsilon(\bu), \bvarphi)_{\Omega_f} = (\varepsilon(\bu), \varepsilon(\bvarphi))_{\Omega_f} - \langle\varepsilon(\bu) \cdot \nu, \bvarphi\rangle_{\Gamma_s},\end{equation}
where recall we are treating the individual trace terms for $\varepsilon (\bu)\cdot\nu$ and $\pi|_{\Gamma_s}$ formally in view of ultimately obtaining the definition of the mixed variational form~\eqref{mixed_variational_nl}. Then a further integration by parts on the pressure $(\nabla \pi, \bvarphi)_{\Omega_f} = -(\pi, \div(\bvarphi))_{\Omega_f} + \langle \pi, \bvarphi \cdot \nu\rangle_{\Gamma_s}$ gives:
\begin{equation}
\begin{split}
&\lambda\,(\bu,\bvarphi)_{\Omega_f}
+(\varepsilon(\bu),\varepsilon(\bvarphi))_{\Omega_f}
+((\bu  \cdot  \nabla)\bu,\bvarphi)_{\Omega_f}\\
&\quad
- (\pi,\div\bvarphi)_{\Omega_f}
-\,\bigl\langle \varepsilon(\bu)  \cdot  \nu,\bvarphi\bigr\rangle_{\Gamma_s}
+\,\bigl\langle \pi,\bvarphi  \cdot  \nu\bigr\rangle_{\Gamma_s}
 = (\bu^*,\bvarphi)_{\Omega_f}.
\end{split}
\end{equation}
Consider the two boundary terms above, and recall that the boundary coupling is $\varepsilon(\bu) \cdot \nu = \sigma(\bw) \cdot \nu + \pi\nu + \frac{1}{2}(\bu \cdot \nu)\bu$ and the duality pairing against a test function $\bvarphi$ gives the cancellation:
\begin{equation}
\begin{split}
-\,\langle \varepsilon(\bu)  \cdot  \nu,\bvarphi\rangle_{\Gamma_s}
& + \cancel{\langle \pi \nu,\bvarphi\rangle_{\Gamma_s}}\\
&= -\,\langle \sigma(\bw)  \cdot  \nu,\bvarphi\rangle_{\Gamma_s}
   -\,\langle \pi\,\nu,\bvarphi\rangle_{\Gamma_s}
   -\tfrac12\,\langle (\bu  \cdot  \nu)\,\bu,\bvarphi\rangle_{\Gamma_s}
   + \cancel{\langle \pi,\bvarphi  \cdot  \nu\rangle_{\Gamma_s}}\,,
\end{split}
\end{equation}
then plugging in we have:
\begin{equation}
\begin{split}
\lambda\,(\bu,\bvarphi)_{\Omega_f}
&+(\varepsilon(\bu),\varepsilon(\bvarphi))_{\Omega_f}
+((\bu  \cdot  \nabla)\bu,\bvarphi)_{\Omega_f}
- (\pi,\div\bvarphi)_{\Omega_f}
\\
&- \langle \sigma(\bw)  \cdot  \nu,\bvarphi\rangle_{\Gamma_s}
-\tfrac12\,\langle (\bu  \cdot  \nu)\,\bu,\bvarphi\rangle_{\Gamma_s}
 = (\bu^*,\bvarphi).
\end{split}
\end{equation}
For the first boundary term with $\sigma(\bw)\cdot\nu$, recall that \begin{equation}\begin{split}-\langle\sigma(\bw) \cdot \nu, \bvarphi|_{\Gamma_s}\rangle_{\Gamma_s} &= (\sigma(\bw), \varepsilon(D_{\lambda}(\bvarphi|_{\Gamma_s})))_{\Omega_s} + (\div\sigma(\bw), D_{\lambda}(\bvarphi|_{\Gamma_s}))_{\Omega_s}
\\
&= (\sigma(\bw), \varepsilon(D_{\lambda}(\bvarphi|_{\Gamma_s})))_{\Omega_s} + ([\lambda^{2} + 1] \bw - (\lambda \bw^{*} + \bz^{*}), D_{\lambda}(\bvarphi|_{\Gamma_s}))_{\Omega_s},\end{split}\end{equation} where for the first equality we use the extension (right inverse of the trace) from $\bvarphi|_{\Gamma_s}$ to $\bvarphi \in \bH^{1}(\Omega_s)$, and for the second equality we recall the previous relation $\lambda^{2}\bw - \div\sigma(\bw) + \bw = \lambda \bw^{*} + \bz^{*}$ in $\Omega_s$ giving $\div\sigma(\bw) = [\lambda^{2}+ 1]\bw - \lambda \bw^{*} - \bz^{*}$. Also for the first equality, the negative sign is using the fact that $\nu$ is interior to $\Omega_s$. Now plugging this back in and also applying \eqref{structure_via_fluid_nl} to decompose $\bw$, we get:
\begin{equation}
\label{eq:final_equation}
\begin{split}
\lambda\,(\bu,\bvarphi)_{\Omega_f}
&+(\varepsilon(\bu),\varepsilon(\bvarphi))_{\Omega_f}
+((\bu  \cdot  \nabla)\bu,\bvarphi)_{\Omega_f}
- (\pi,\div\bvarphi)_{\Omega_f}
\\
&+ \tfrac{1}{\lambda}\,(\sigma(D_{\lambda}(\bu|_{\Gamma_s})),\varepsilon(D_{\lambda}(\bvarphi|_{\Gamma_s})))_{\Omega_s}
+ \frac{\lambda^2 + 1}{\lambda}\,(D_{\lambda}(\bu|_{\Gamma_s}),D_{\lambda}(\bvarphi|_{\Gamma_s}))_{\Omega_s}
\\
&- \tfrac12\,\langle (\bu  \cdot  \nu)\,\bu,\bvarphi\rangle_{\Gamma_s} =- (\sigma(\bw_0),\varepsilon(D_{\lambda}(\bvarphi|_{\Gamma_s})))_{\Omega_s}
\\
&- [\lambda^{2}+1]\,(\bw_0,D_{\lambda}(\bvarphi|_{\Gamma_s}))_{\Omega_s}
+ ((\lambda\,\bw^*+\bz^*),D_{\lambda}(\bvarphi|_{\Gamma_s}))_{\Omega_s}
+ (\bu^*,\bvarphi)_{\Omega_f}.
\end{split}
\end{equation}
Now we define $a( \cdot ; \cdot , \cdot)$ to be all of the terms on the LHS of \eqref{eq:final_equation} except for the $(\pi, \div\bvarphi)_{\Omega_f}$ which will be part of the bilinear form $b( \cdot, \cdot)$, and the forcing term $F(\cdot)$ to be the terms in the RHS of \eqref{eq:final_equation}. Specifically we define the nonlinear form $a_{\lambda}(\cdot; \cdot, \cdot): \bSigma \times \bSigma \times \bSigma \to \mathbb{R}$ as:
\begin{equation}
\label{mixed_variational_nl_a}
\begin{alignedat}{2}
a_{\lambda}(\bomega; \bpsi, \bvarphi)
  &:= \lambda(\bpsi, \bvarphi)_{\Omega_f} + (\varepsilon(\bpsi), \varepsilon(\bvarphi))_{\Omega_f} + ((\bomega \cdot \nabla)\bpsi, \bvarphi)_{\Omega_f} \\ & + \frac{1}{\lambda}(\sigma(D_{\lambda}(\bpsi|_{\Gamma_s})), \varepsilon(D_{\lambda}(\bvarphi|_{\Gamma_s})))_{\Omega_s} \\ & + \frac{\lambda^2 + 1}{\lambda}(D_{\lambda}(\bpsi|_{\Gamma_s}), D_{\lambda}(\bvarphi|_{\Gamma_s}))_{\Omega_s} - \frac{1}{2}\langle(\bomega \cdot \nu)\bpsi, \bvarphi\rangle_{\Gamma_s}
  &\quad& \forall\,\bomega, \bpsi, \bvarphi \in \bSigma,
\end{alignedat}
\end{equation}
with forcing term $F \in \bSigma^{'}$ defined by
\begin{equation}
\begin{alignedat}{2}
F(\bvarphi)
  &:= (\bu^{*}, \bvarphi)_{\Omega_f} + (\lambda \bw^{*} + \bz^{*}, D_{\lambda}(\bvarphi|_{\Gamma_s}))_{\Omega_s} \\& - (\sigma(\bw_0), \varepsilon(D_{\lambda}(\bvarphi|_{\Gamma_s})))_{\Omega_s} - [\lambda^{2}+1](\bw_0, D_{\lambda}(\bvarphi|_{\Gamma_s}))_{\Omega_s}
  &\quad& \forall\,\bvarphi \in \bSigma.
\end{alignedat}
\end{equation}
In addition we define the bilinear form $b(\cdot, \cdot) : \bSigma \times L^{2}(\Omega_f) \to \mathbb{R}$ by:
\begin{equation}
\begin{alignedat}{2}
b(\bvarphi, \mu)
  &:= -(\mu, \div\bvarphi)_{\Omega_f}
  &\quad& \forall\,\bvarphi \in \bSigma, \mu \in L^{2}(\Omega_f).
\end{alignedat}
\end{equation}
Then we have a nonlinear mixed variational problem of finding a pair $[\bu, \pi] \in \bSigma \times L^{2}(\Omega_f)$ that solves:
\begin{equation}
\begin{alignedat}{2}
a_{\lambda}(\bu;\bu,\bvarphi)  +  b(\bvarphi,\pi)
  &= F(\bvarphi),
  &\quad& \forall\,\bvarphi\in \bH_{\Gamma_f,0}^{1}(\Omega_f),\\
b(\bu,\mu)
  &= 0,
  &\quad& \forall\mu\in L^{2}(\Omega_f).
\end{alignedat}
\label{mixed_variational_nl}
\end{equation}

\subsection{Analytical conditions for existence and uniqueness of the mixed variational form}
\label{maximality_formal_begin}
For the following, we adopt the notational simplification $a \equiv a_{\lambda}$, and prove the conditions of Theorem~\ref{nonlinear_infsup_theorem}.

\paragraph{Uniform $\bV$-ellipticity of $a( \cdot ; \cdot , \cdot )$.}
The claim is there exists $\alpha > 0$ such that for all $\bvarphi, \bomega$ in $\bV$, $a(\bomega; \bvarphi, \bvarphi) \geq \alpha \|\bvarphi\|_{\bX}^{2}$, with $\bV = \text{ker}(B)$, of divergence-free elements in $\bX = \bSigma$.
We have 
\begin{equation}
\begin{aligned}
a(\bomega; \bvarphi, \bvarphi) &= \lambda \|\bvarphi\|_{0, \Omega_f}^2 + \|\varepsilon(\bvarphi)\|_{0, \Omega_f}^2 + \frac{1}{\lambda}(\sigma(D_{\lambda}(\bvarphi|_{\Gamma_s})), \varepsilon(D_{\lambda}(\bvarphi|_{\Gamma_s})))_{\Omega_s} \\
&\quad + \frac{\lambda^2 + 1}{\lambda} \| D_{\lambda}(\bvarphi|_{\Gamma_s})\|_{0, \Omega_s}^2 + ((\bomega \cdot \nabla)\bvarphi,\bvarphi)_{\Omega_f} - \frac{1}{2}\langle(\bomega \cdot \nu)\bvarphi, \bvarphi\rangle_{\Gamma_s} \\
&\geq \|\varepsilon(\bvarphi)\|_{0, \Omega_f}^2 \geq C_{K}\|\bvarphi\|_{1, \Omega_f}^2,
\end{aligned}
\end{equation}
where the two terms above cancel using $\div(\bomega) = 0$, using vector calculus manipulations. The very last bound follows from Korn's second inequality. To check positivity of the remaining term $\frac{1}{\lambda}(\sigma(D_{\lambda}(\bvarphi|_{\Gamma_s})), \varepsilon(D_{\lambda}(\bvarphi|_{\Gamma_s})))_{\Omega_s} \geq 0$, recall for $\widetilde\bw \in \bH^{1}(\Omega_s)$ that $\sigma_{ij}(\widetilde\bw) = \lambda_{s}\sum_{k=1}^{n}\varepsilon_{kk}(\widetilde\bw)\delta_{ij} + 2\mu_{s}\varepsilon_{ij}(\widetilde\bw)$, with $\lambda_{s}, \mu_{s} > 0$ in linear elasticity. Recall also that the stress and strain tensors are as defined in~\eqref{eq:stress_tensor_nl}.
We then get for $\widetilde\bw = D_{\lambda}(\bvarphi|_{\Gamma_s})$:
\begin{equation}\label{vec_calc}(\sigma(\widetilde\bw), \varepsilon(\widetilde\bw))_{\Omega_s} = 2\mu_s(\varepsilon(\widetilde\bw), \varepsilon(\widetilde\bw))_{\Omega_s} + \lambda_s(\text{tr}\varepsilon(\widetilde\bw)I, \varepsilon(\widetilde\bw))_{\Omega_s}.\end{equation}
The last term in~\eqref{vec_calc} is $\lambda\int_{\Omega_s}(\text{tr} \varepsilon(\widetilde\bw)) I : \varepsilon(\widetilde\bw)\, dx$ where $I : \varepsilon(\widetilde\bw) = \text{tr}\varepsilon(\widetilde\bw)$, and so the last term is $\lambda_s \|\text{tr}\varepsilon(\widetilde\bw)\|_{L^{2}(\Omega_s)}^2 \geq 0$.
Hence we get uniform $\bV$-ellipticity with the ellipticity constant $\alpha = C_K$, or more generally $\alpha = C_{K}\eta$ for the kinematic viscosity $\eta$ added to the ~\ref{mixed_variational_nl_a} term: $\eta(\varepsilon(\bpsi), \varepsilon(\bvarphi))_{\Omega_f}$.

\paragraph{Sequentially weakly continuous.}
This is the claim that for $\bpsi_k \rightharpoonup \bpsi$ in $\bV$ gives \begin{equation*}a(\bpsi_k ; \bpsi_k, \bvarphi) \to a(\bpsi; \bpsi, \bvarphi) \quad\text{ for all } \bvarphi \in \bV.\end{equation*}
We have:
\begin{equation}
\begin{aligned}
&|a(\bpsi_k ; \bpsi_k, \bvarphi) - a(\bpsi; \bpsi, \bvarphi)| \\
&\qquad \leq |\lambda(\bpsi_k, \bvarphi)_{\Omega_f} - \lambda(\bpsi, \bvarphi)_{\Omega_f}| \, +\,  |(\varepsilon(\bpsi_k), \varepsilon(\bvarphi))_{\Omega_f} - (\varepsilon(\bpsi), \varepsilon(\bvarphi))_{\Omega_f}| \\
&\qquad + |((\bpsi_k \cdot \nabla)\bpsi_k, \bvarphi)_{\Omega_f} - ((\bpsi \cdot \nabla)\bpsi, \bvarphi)_{\Omega_f}| \\
&\qquad + \bigg|\frac{1}{\lambda}(\sigma(D_{\lambda}(\bpsi_k |_{\Gamma_s})), \varepsilon(D_{\lambda}(\bvarphi|_{\Gamma_s})))_{\Omega_s} - \frac{1}{\lambda}(\sigma(D_{\lambda}(\bpsi|_{\Gamma_s})), \varepsilon(D_{\lambda}(\bvarphi|_{\Gamma_s})))_{\Omega_s}\bigg| \\
&\qquad + |\frac{\lambda^2 + 1}{\lambda}(D_{\lambda}(\bpsi_{k}|_{\Gamma_s}), D_{\lambda}(\bvarphi|_{\Gamma_s}))_{\Omega_s} - \frac{\lambda^2 + 1}{\lambda}(D_{\lambda}(\bpsi|_{\Gamma_s}), D_{\lambda}(\bvarphi|_{\Gamma_s}))_{\Omega_s} | \\
&\qquad + \bigg|-\frac{1}{2}\langle(\bpsi_k \cdot \nu)\bpsi_k, \bvarphi\rangle_{\Gamma_s} + \frac{1}{2}\langle(\bpsi \cdot \nu)\bpsi, \bvarphi\rangle_{\Gamma_s} \bigg|.
\end{aligned}
\end{equation}

\bigskip 

\noindent For each term we have:
\begin{enumerate}
    \item $\bpsi_k \rightharpoonup \bpsi$ in $V$ implies $\bpsi_k \to \bpsi$ in $\bL^{2}(\Omega_f)$ by Rellich, giving $\lambda(\bpsi_k, \bvarphi) \to \lambda(\bpsi, \bvarphi)$ by continuity of $(\cdot, \bvarphi) : \bL^{2}(\Omega_f) \to \mathbb{R}$.
    \item First we have $\varepsilon : \bV \to [L^{2}(\Omega_f)]^{n \times n}$ is bounded and linear, and so $\bpsi_k \rightharpoonup \bpsi$ implies $\varepsilon(\bpsi_k) \rightharpoonup \varepsilon(\bpsi)$ in $[L^{2}(\Omega_f)]^{n\times n}$. (Recall in general: if $T$ is bounded and linear, $T^{*}$ exists so if $\bpsi_k \rightharpoonup \bpsi$ then by definition $\langle \bpsi_k, T^{*}\Theta\rangle \to \langle \bpsi, T^{*}\Theta\rangle$ gives $\langle T\bpsi_k, \Theta \rangle \to \langle T\bpsi, \Theta \rangle$.) Then since $\varepsilon(\bpsi_k) \rightharpoonup \varepsilon(\bpsi)$ in $[L^{2}(\Omega_f)]^{n\times n}, (\varepsilon(\bpsi_k), \Theta) \to (\varepsilon(\bpsi), \Theta)$ (or equivalently $\langle L_{\Theta}, \varepsilon(\bpsi_k)\rangle \to \langle L_{\Theta}, \varepsilon(\bpsi)\rangle$ by Riesz representation ) for any $\Theta \in [L^{2}(\Omega_f)]^{n \times n}$, and in particular for $\Theta = \varepsilon(\bvarphi)$.
    \item This is just the trilinear form on the set of test functions $\bV$ where each element is Dirichlet on the boundary of $\Gamma_f$ but not $\Gamma_s$, and we apply the same density procedure as in \cite{girault1986fem}.
    \item Convergence of the term $(\frac{1}{\lambda}(\sigma(D_{\lambda}(\bpsi_k |_{\Gamma_s})), \Theta) \to (\frac{1}{\lambda}\sigma(D_{\lambda}(\bpsi|_{\Gamma_s}), \Theta)$ for any $\Theta \in [L^{2}(\Omega_s)]^{n \times n}$ just like for the other linear terms, with $\Theta = \varepsilon(D_{\lambda}(\bvarphi|_{\Gamma_s}))_{\Omega_s}$.
    \item For the nonlinear boundary term: Since $\bpsi_{k} \rightharpoonup \bpsi$ in $\bV$, by compactness of the Sobolev trace map into $\bL^{2}(\Gamma_s)$, we have $\bpsi_{k}|_{\Gamma_s} \to \bpsi|_{\Gamma_s}$ strongly in $\bL^{2}(\Gamma_s)$. Now 
    \begin{equation}
    \begin{aligned}
    |\langle(\bpsi_k \cdot \nu)\bpsi_k, \bvarphi\rangle - \langle(\bpsi \cdot \nu)\bpsi, \bvarphi\rangle| \, 
    = |&\langle((\bpsi_k - \bpsi) \cdot \nu) \bpsi_k, \bvarphi\rangle_{\Gamma_s} \\
    &+ \langle (\bpsi \cdot \nu) (\bpsi_k - \bpsi), \bvarphi\rangle_{\Gamma_s}|,
    \end{aligned}
    \end{equation}
    by adding and subtracting $(\bpsi \cdot \nu)\bpsi_k$.
For the first term, we use H\"{o}lder's to get
\begin{equation}
    \langle((\bpsi_k - \bpsi) \cdot \nu) \bpsi_k, \bvarphi\rangle_{\Gamma_s} | \, \leq \|\bpsi_k - \bpsi\|_{\bL^{2}(\Gamma_s)} \|\bpsi_k \|_{\bL^{4}(\Gamma_s)}\|\bvarphi\|_{\bL^{4}(\Gamma_s)} \to 0.
\end{equation}
To get this, note $\bpsi_k \rightharpoonup \bpsi$ in $\bH^{1}(\Omega_f)$, so $\|\bpsi_k \|_{1, \Omega_f} < \infty$, then from trace continuity and Sobolev embedding for $\bH^{1/2}(\Gamma_s) \subset \bL^{4}(\Gamma_s)$ in both $n = 2, 3$, we get $\|\bpsi_k \|_{L^{4}(\Gamma_s)} < \infty$. Then apply $\bpsi_k \to \bpsi$ in $\bL^{2}(\Gamma_s)$.
\\ For the second term, we get similarly \begin{equation}|\langle \bpsi \cdot \nu (\bpsi_k - \bpsi), \bvarphi\rangle_{\Gamma_s}| \, \leq \|\bpsi\|_{\bL^{4}(\Gamma_s)}\|\bpsi_k - \bpsi\|_{\bL^{2}(\Gamma_s)} \|\bvarphi\|_{\bL^{4}(\Gamma_s)}.\end{equation}
\end{enumerate}

\paragraph{Locally Lipschitz continuity.}
The claim is that $\bomega \mapsto \mathcal{P}_{\bX} A(\bomega)$ is locally Lipschitz continuous. (Recall $A(\bomega) : \bX \to \bX'$ where $(A(\bomega)\bpsi, \bvarphi) = a(\bomega; \bpsi, \bvarphi)$ and $\mathcal{P}_{\bX} : \bX' \to \bV'$ is the projection where $(\mathcal{P}_{\bX} \ell, \bvarphi) = (\ell, \bvarphi)$ for all $\bvarphi \in \bV$, and here $\ell = F$). Equivalently we have there exists a continuous and monotonic increasing $L : \mathbb{R}_{+} \to \mathbb{R}_{+}$ such that for all $\delta > 0$, 
$|a(\bomega_1 ; \bpsi, \bvarphi) - a(\bomega_2 ; \bpsi, \bvarphi)| \leq L(\delta) \|\bpsi\|_{\bX}\|\bvarphi\|_{\bX}\|\bomega_1 - \bomega_2\|_{\bX}$ for all $\bpsi$ and $\bvarphi$ in $\bV$, and for all $\bomega_1, \bomega_2 \in \mathbf{S}_{\delta} = \{\bomega \in \bV; \|\bomega\|_{\bX} \leq \delta \}$.
\par Now consider 
\begin{equation}
\label{after_cancel}
\begin{aligned}
|a(\bomega_1 ; \bpsi, \bvarphi) - a(\bomega_2, \bpsi, \bvarphi)| 
= |&((\bomega_1 \cdot \nabla)\bpsi, \bvarphi)_{\Omega_f} - ((\bomega_2 \cdot \nabla)\bpsi, \bvarphi)_{\Omega_f} \\
 &- \frac{1}{2}\langle(\bomega_1 \cdot \nu)\bpsi, \bvarphi\rangle_{\Gamma_s} + \frac{1}{2}\langle(\bomega_2 \cdot \nu)\bpsi, \bvarphi\rangle_{\Gamma_s}|,
\end{aligned}
\end{equation}
with the terms that lack $\bomega$ cancelling. We can use the known fact (see \cite{girault1986fem}) that the trilinear (advection) form is locally Lipschitz continuous with $L(\delta) = \mathcal{N}$, with \begin{equation}\mathcal{N} := \sup_{\bpsi, \bvarphi, \bomega \in \bV} \frac{a_{1}(\bomega; \bpsi, \bvarphi)}{|\bpsi|_{1, \Omega_f} |\bvarphi|_{1, \Omega_f} |\bomega|_{1, \Omega_f} }.\end{equation} For the remaining nonlinear term at the interface $\Gamma_s$, we consider in general:
\begin{equation}
\begin{aligned}
|\langle(\bomega \cdot \nu)\bpsi, \bvarphi\rangle_{\Gamma_s}| 
&= \left|\int_{\Gamma_s} (\bomega \cdot \nu)(\bpsi \cdot \bvarphi)d\Gamma_s \right| \\
&\leq \|\bomega\|_{\bL^{2}(\Gamma_s)} \|\bpsi\|_{\bL^{4}(\Gamma_s)} \|\bvarphi\|_{\bL^{4}(\Gamma_s)} \\
&\leq C_{T}\|\bomega\|_{1, \Omega_f} \|\bpsi\|_{1, \Omega_f} \|\bvarphi\|_{1, \Omega_f}.
\end{aligned}
\end{equation}
To get these bounds, first we have pointwise in $\mathbb{R}^n$ that $|(\bomega \cdot \nu)(\bpsi \cdot \bvarphi)| \leq |\bomega \cdot \nu| |\bpsi| |\bvarphi|$, and then apply H\"{o}lder's inequality to $p = |(\bomega \cdot \nu)|$, $g = |\bpsi| |\bvarphi|$ and $\| |\bpsi| |\bvarphi| \|_{\bL^{2}(\Gamma_s)}$ to get:
\begin{equation}
\begin{aligned}
\int_{\Gamma_s}|\bomega \cdot \nu (\bpsi \cdot \bvarphi) |\,d\Gamma_s 
&\leq \|\bomega \cdot \nu\|_{\bL^{2}(\Gamma_s)} \|\bpsi\|_{\bL^{4}(\Gamma_s)} \|\bvarphi\|_{\bL^{4}(\Gamma_s)} \\
&\leq C_{T}C_{s_1}C_{s_2} \|\bomega\|_{1, \Omega_f} \|\bpsi\|_{1, \Omega_f} \|\bvarphi\|_{1, \Omega_f},
\end{aligned}
\end{equation}
by applying trace continuity and Sobolev embedding.

Consequently in total we get:
\begin{equation}|\langle((\bomega_1 - \bomega_2) \cdot \nu) \bpsi, \bvarphi\rangle| \leq C\|\bomega_1 - \bomega_2\|_{1, \Omega_f}\|\bpsi\|_{1, \Omega_f} \|\bvarphi\|_{1, \Omega_f},\end{equation}
with $C = C_{T}C_{s_1}C_{s_2}$, and $L(\delta) = \mathcal{N} + C$.

\paragraph{Size condition on the Lipschitz constant and parameters.} This is the general condition that:
\begin{equation}\frac{\|\mathcal{P}_{\bX} F \|_{\bV'}}{\alpha^2} L\left(\frac{\|\mathcal{P}_{\bX} F\|_{\bV'}}{\alpha} \right) < 1,\end{equation}
which in this case is simply the condition that \begin{equation}\|\mathcal{P}_{\bX} F\|_{\bV'} < \frac{C_{K}^{2}\eta^2}{C + \mathcal{N}},\end{equation} since $\alpha = C_{K}\eta$ and $L\left(\frac{\|\mathcal{P}_{\bX} F\|_{\bV'}}{\alpha} \right) = \mathcal{N} + C$.

\paragraph{Inf-sup property of $b( , )$.} For the general Lipschitz case, we use the same proof as in \cite{avalos_mu_2026}, or equivalently in \cite{dvorak2008_phd}.

\subsection{Analytical conditions for the truncated system}
\label{truncated_adjustments}

\paragraph{Weak sequential continuity of the diagonal map.} Since $\gamma<1/2$, the embedding $\bV\hookrightarrow \bZ_0\equiv D(\Lambda^\gamma)$ is compact, giving $\bpsi_k\to \bpsi$ strongly in $\bZ_0$. Therefore:
\begin{equation}\label{eq:Psi_convergence}
  \Psi_m(\bpsi_k)\to\Psi_m(\bpsi),
\end{equation}
and this gives weak sequential compactness for the truncated version of the system. In particular, recall that the untruncated trilinear form \eqref{eq:b_definition} is such that  $\bpsi_k\rightharpoonup \bpsi$ in $\bV$ gives $b(\bpsi_k;\bpsi_k,\bvarphi)\to b(\bpsi;\bpsi,\bvarphi)$ for all $\bvarphi \in \bV$. Then since $\Psi_{m}(\bpsi_k) \to \Psi_{m}(\bpsi)$, we have:
\begin{equation}\Psi_{m}(\bpsi_k) b(\bpsi_k;\bpsi_k,\bvarphi)\to \Psi_{m}(\bpsi)b(\bpsi;\bpsi,\bvarphi)\quad \text{ for all } \bvarphi \in \bV.\end{equation}

\paragraph{Local Lipschitz continuity of the truncated trilinear form.} To show this property for the truncated version of the system, it suffices to show it for the trilinear term \eqref{eq:bn_trilinear} which is left after cancellation in \eqref{after_cancel}:
\begin{equation*}
  b_m(\bomega;\bpsi,\bvarphi)
  \equiv
  \Psi(\bomega)b(\bomega;\bpsi,\bvarphi) \quad \text{ for all } \bomega, \bpsi, \bvarphi \in \bX.
\end{equation*}

\noindent Specifically, the local Lipschitz continuity is: let $\bomega_1,\bomega_2\in \bV$ lie in a ball of radius $\delta$ in $\bX$, and let $\bpsi,\bvarphi\in \bX$.  Then
\begin{equation}\label{eq:trilinear_lipschitz_final}
  |b_m(\bomega_1;\bpsi,\bvarphi)-b_m(\bomega_2;\bpsi,\bvarphi)|
  \le L_m(\delta)\|\bpsi\|_\bX\|\bvarphi\|_\bX\|\bomega_1-\bomega_2\|_\bX.
\end{equation}
To show this, one takes the difference $b_m(\bomega_1;\bpsi,\bvarphi)-b_m(\bomega_2;\bpsi,\bvarphi)$ and then applies the bounds $|b(\bw;\bu,\bv)| \le C\|\bw\|_\bX\|\bu\|_\bX\|\bv\|_\bX$ for  $\bw\in \bX$ and $\bu,\bv\in \bX$, and also applies the Lipschitz truncation \eqref{eq:psi_lipschitz} using $\bX\hookrightarrow \bZ_0=D(\Lambda^\gamma)$ continuously.

\subsection{Recovery of other variables and domain properties}
\label{maximality_proof_2_nl}

Now that we have $[\bu, \pi] \in \bSigma \times L^{2}(\Omega_f)$ solves~\eqref{mixed_variational_nl}, we observe that the second equation gives:
\begin{equation}
\bu \in \bSigma  \quad \text{ ; }  \quad \div(\bu) = 0 \text{ in } \Omega_f.
\end{equation}
We integrate by parts on the first equation to get:
\begin{equation}
\begin{alignedat}{2}
\lambda(\bu, \bvarphi)_{\Omega_f} - (\text{div}(\varepsilon(\bu)), \bvarphi)_{\Omega_f} + (\nabla \pi, \bvarphi)_{\Omega_f} + ((\bu \cdot \nabla)\bu, \bvarphi)_{\Omega_f} &\quad& \text{ for all }\,\bvarphi \in \mathbf{\mathcal{D}}(\Omega_f).
\end{alignedat}
\end{equation}
Hence
\begin{equation}
\begin{alignedat}{2}
\lambda \bu - \text{div}(\varepsilon(\bu)) + \nabla \pi + (\bu \cdot\nabla)\bu = \bu^*,
\end{alignedat}
\end{equation}
where notice $\div(\bu) = 0$ and $\bu|_{\Gamma_f} = 0$ and hence (\hyperlink{domain1_nl}{D.1}), so $\lambda \bu \in \mathcal{\bH}_f$ and so $-\div(\varepsilon(\bu)) + \nabla \pi+ (\bu \cdot \nabla)\bu \in \mathcal{\bH}_f$ giving (\hyperlink{domain4a_nl}{D.4a}). This gives $\varepsilon(\bu) \cdot \nu - \pi\nu - \frac{1}{2}(\bu \cdot \nu)\bu \in \bH^{-1/2}(\Gamma_s)$.

\par Then we can recover the elastic variable $\bw$ by use of the relation in~\eqref{structure_via_fluid_nl}. By construction, we have $\bw \in \bH^{1}(\Omega_s)$ and~\eqref{structure_bvp_nl}, the expression for which giving $\div(\varepsilon(\bw)) \in \bL^{2}(\Omega_s)$ and hence (\hyperlink{domain2_nl}{D.2}).

\par Now we consider whether $\bw$ satisfies the boundary relation of (\hyperlink{domain4b_nl}{D.4b}). By~\eqref{mixed_variational_nl} and~\eqref{structure_via_fluid_nl}, we get
\begin{equation}
\begin{alignedat}{2}
\lambda(\bu, \bvarphi)_{\Omega_f} &+ (\varepsilon(\bu), \varepsilon(\bvarphi))_{\Omega_f} - (\pi, \text{div}\bvarphi)_{\Omega_f} \\ &+ ((\bu \cdot \nabla)\bu, \bvarphi)_{\Omega_f} - \frac{1}{2}\langle(\bu\cdot\nu)\bu, \bvarphi\rangle_{\Gamma_s} \\ 
& + (\sigma(\bw), \varepsilon(D_{\lambda}(\bvarphi|_{\Gamma_s})))_{\Omega_s} + (\lambda^{2} + 1)(\bw, D_{\lambda}(\bvarphi|_{\Gamma_s}))_{\Omega_s} \\
&= (\bu^{*}, \bvarphi)_{\Omega_f} + (\lambda \bw^{*} + \bz^{*}, D_{\lambda}(\bvarphi|_{\Gamma_s}))_{\Omega_s}, \quad& \text{ for all }\,\bvarphi \in \bSigma.
\end{alignedat}
\end{equation}
Then integrate by parts on $(\varepsilon(\bu), \varepsilon(\bvarphi))_{\Omega_f} - (\pi, \div(\bvarphi))_{\Omega_f} = \langle \varepsilon(\bu) \cdot \nu - \pi\nu - \frac{1}{2}(\bu \cdot \nu)\bu, \bvarphi\rangle_{\Gamma_s} - (\bF, \bvarphi)_{\Omega_f} - b(\bu, \bu, \bvarphi)$ using $\varepsilon(\bu) \cdot \nu - \pi\nu - \frac{1}{2}(\bu \cdot \nu)\bu \in \bH^{-1/2}(\Gamma_s)$, and also the trace regularity for $\sigma(\bw) \cdot \nu \in \bH^{-1/2}(\Gamma_s)$, and we have
\begin{equation}
\begin{alignedat}{2}
\lambda(\bu, \bvarphi)_{\Omega_f} &+ \langle\varepsilon(\bu) \cdot \nu - \pi \nu - \frac{1}{2}(\bu \cdot\nu)\bu, \bvarphi\rangle_{\Gamma_s} - (\bF, \bvarphi)_{\Omega_f}  \\& - b(\bu, \bu, \bvarphi) + ((\bu\cdot \nabla)\bu, \bvarphi)_{\Omega_f} - \frac{1}{2}\langle(\bu \cdot \nu)\bu, \bvarphi\rangle_{\Gamma_s}  \\
& - (\text{div}\sigma(\bw), D_{\lambda}(\bvarphi|_{\Gamma_s}))_{\Omega_s} - \langle\sigma(\bw) \cdot \nu, \bvarphi|_{\Gamma_s}\rangle_{\Gamma_s}  \\
& + (\lambda^{2} + 1)(\bw, D_{\lambda}(\bvarphi|_{\Gamma_s}))_{\Omega_s}  \\
&= (\bu^{*}, \bvarphi)_{\Omega_f} + (\lambda \bw^{*} + \bz^{*}, D_{\lambda}(\bvarphi|_{\Gamma_s}))_{\Omega_s}, \quad& \text{ for all }\,\bvarphi \in \bSigma.
\end{alignedat}
\end{equation}
Then by applying~\eqref{eq:fluideq_nl} and $((\bu \cdot \nabla)\bu, \bvarphi)_{\Omega_f} - \frac{1}{2}\langle(\bu\cdot\nu)\bu, \bvarphi\rangle_{\Gamma_s} = b(\bu, \bu, \bvarphi),$ for fluid interior terms and and~\eqref{structure_bvp_nl} for structure interior terms we get:
\begin{equation}
\begin{alignedat}{2}
\langle\varepsilon(\bu) \cdot \nu - \pi \nu - \frac{1}{2}(\bu\cdot\nu)\bu, \bvarphi\rangle_{\Gamma_s} - \langle\sigma(\bw) \cdot \nu, \bvarphi|_{\Gamma_s}\rangle_{\Gamma_s} = 0,  \quad& \text{ for all }\,\bvarphi \in \bSigma,
\end{alignedat}
\end{equation}
and we infer (using surjectivity of the Sobolev trace map) that:
\begin{equation}
[\varepsilon(\bu) \cdot \nu - \pi \nu - \frac{1}{2}(\bu\cdot\nu)\bu]_{\Gamma_s} = \sigma(\bw) \cdot \nu \text{ in } \bH^{-1/2}(\Gamma_s).
\end{equation}
Finally set
\begin{equation}
\bz = \lambda \bw - \bw^{*} \in \bH^{1}(\Omega_s),
\end{equation}
and from the~\eqref{structure_bvp_nl} we get
\begin{equation}
\bz|_{\Gamma_s} = [\bu + \bw^{*}]_{\Gamma_s} - \bw^{*}|_{\Gamma_s} = \bu|_{\Gamma_s},
\end{equation}
and get (\hyperlink{domain3_nl}{D.3}) and also get the two structure equations (using (\hyperlink{domain3_nl}{D.3}) and~\eqref{structure_bvp_nl} ), hence get the total range condition~\eqref{resolvent_nl}, with solution $[\bu, \bw, \bz] \in D(\mathcal{A})$ as specified in (\hyperlink{domain1_nl}{D.1})--(\hyperlink{domain4_nl}{D.4}). This shows the maximality property for $\mathcal{A}$. (Where notice that unlike \cite{avalos2008maximality} or \cite{avalos_mu_2026} we only needed trace regularity for $\varepsilon(\bu) \cdot \nu - \pi\nu - \frac{1}{2}(\bu\cdot\nu)\bu \in \bH^{-1/2}(\Gamma_s)$.) Note that due to maximality, we get density of $D(\mathcal{A}) \subset \bH$ in the usual manner (see \cite{barbu2007existence}), using the resolvent operator.

\section{Well-posedness of solutions to the time-varying PDE}

\par There are a number of further results about the time-varying PDE model. For the special case of a smooth $C^2$ domain, we note that the exact same procedure as in \cite{barbu2007existence} leads to the existence of global-in-time energy-level weak solutions. Specifically: for sufficiently smooth boundary geometry of $\Omega_f$, we have that $\bY_m$ the truncated semigroup solution with $\bY_{0} \in \bH$ is such that the solution $\bY$ also satisfies (by passing to limits) the weak form of the truncated PDE, and with the same regularity (Thm 3.2 in \cite{barbu2007existence}). Then by passage to weak limits and uniform boundedness, we get global existence of weak, energy-level solutions for the non-truncated system (Thm 3.6 in \cite{barbu2007existence}). Hence for the special case of sufficiently smooth domains, we have a new proof of the known result of the global well-posedness of weak solutions, which was upgraded to strong solutions (given some additional compatibility conditions) in \cite{barbu2008smoothness}.
\par The following will show an additional consequence of our nonlinear semigroup generation proof in Theorem~\ref{truncated_wellposedness}: local-in-time well-posedness of strong solutions, which holds in general \emph{Lipschitz} domains, using methods that are partly influenced by both \cite{barbu2007existence} and \cite{yoshida1984nonlinear}.

\subsection{Local in time well-posedness for arbitrary Lipschitz domains }

For the following well-posedness results, we first define a large class of functions known as local strong domain solutions (LSDS), whose regularity properties are satisfied by the truncated semigroup solutions. Then we show local-in-time well-posedness in the Hadamard sense for the class LSDS, which refers to existence, uniqueness and continuous dependence on initial data. In particular: we show the existence of truncated solutions that in fact solve the un-truncated solutions locally in time (that is, belong to the class LSDS, in Theorem~\ref{thm:local-wellposedness}(i)). The uniqueness result of Theorem~\ref{thm:local-wellposedness}(ii) is proved with respect to the large LSDS class, locally in time. Finally there is a result of local continuous dependence in the energy norm (stated for graph neighborhoods).

The following results are valid for any choice of fractional power $3/8 \leq \gamma < 1/2$, in both dimensions 2 and 3 (where the lower bound for 3/8 ensures dissipativity of each truncated PDE system). The same results hold by use of fractional Sobolev spaces instead of the form operator $\Lambda$.

\bigskip

\begin{mydefinition}[Local strong domain solution (LSDS)]
\label{def:strong-graph-solution}
Let $\bY_0\in D(\mathcal{A})$.  A \textit{local strong domain solution} (LSDS) of
the untruncated problem on $[0,\tau]$ is a function $\bY(t)=[\bu(t),\bw(t),\bz(t)]$ such that:
\begin{equation}
        \bY\in W^{1,\infty}_{loc}([0,\tau);\bH)
        \quad\text{and}\quad
        \bY(0)=\bY_0,
\end{equation}
where the notation $W^{1, \infty}_{loc}$ denotes that for every $T\in(0,\tau)$, $\bY\in W^{1,\infty}(0,T;\bH)$. In particular, $\bY\in C([0,\tau);\bH)$.  If the solution is defined at the endpoint $\tau$, we additionally require $\bY\in C([0,\tau];\bH)$. Further we require:
\begin{equation}
        \bY(t)\in D(\mathcal{A})
        \quad\text{for a.e. }t\in(0,\tau),
\end{equation}
\begin{equation}
\label{equation_c}
        \bY_t(t)=\mathcal{A} \bY(t)
        \quad\text{for a.e. }t\in(0,\tau).
\end{equation}
The equation in \eqref{equation_c} is understood in the ambient Hilbert space $\bH$.
\end{mydefinition}

\bigskip

\begin{mytheorem}[Local well-posedness in the Hadamard sense]
\label{thm:local-wellposedness}

We have the following existence, uniqueness and continuous dependence results of LSDS, for a sufficiently small time interval $[0, \tau)$, $\tau > 0$ that depends on the initial data $\bY_0$:

\begin{enumerate}[label=(\roman*)]
\item \textbf{Existence of LSDS.} Let $\bY_0=[\bu_0,\bw_0,\bz_0]\in D(\mathcal{A})$, then there exist $\tau>0$ and a LSDS $\bY$ of the untruncated FSI problem on $[0,\tau]$ with $\bY(0)=\bY_0$.
Moreover, the constructed solution satisfies the stronger regularity (at the endpoint $\tau$)
\begin{equation}
\label{wp_stronger_1}
        \bY\in W^{1,\infty}(0,\tau;\bH),
\end{equation}
and the stronger pointwise domain invariance
\begin{equation}
\label{wp_stronger_2}
        \bY(t)\in D(\mathcal{A})
        \quad\text{for every }t\in[0,\tau].
\end{equation}
Furthermore,
\begin{equation}
\label{wp_stronger_3}
        \bu\in L^\infty(0,\tau;\bV)
        \cap C([0,\tau];D(\Lambda^\theta)),
        \qquad 0<\theta<1/2.
\end{equation}
In particular,
\begin{equation}
\label{wp_stronger_4}
        \Lambda^{\gamma}\bu\in C([0,\tau];\bZ_2).
\end{equation}

\item \textbf{Local uniqueness within LSDS.} Further, we have local uniqueness in the class LSDS: Let $\bY_0\in D(\mathcal{A})$.  Let $\bY$ and $\widetilde \bY$ be two LSDS of the untruncated problem, in the sense of
Definition~\ref{def:strong-graph-solution}, with the same initial datum
$\bY_0$.  Suppose that $\bY$ is defined on $[0,\tau_1)$ and that $\widetilde \bY$ is defined on $[0,\tau_2)$.  Set
\[
        \tau_c:=\min\{\tau_1,\tau_2\}.
\]
Then
\[
        \bY(t)=\widetilde \bY(t),
        \qquad 0\le t<\tau_c .
\]

\item \textbf{Local continuous dependence in the energy norm.} Fix $\bY_0\in D(\mathcal{A})$.  Then there exist a cutoff level $m>0$,
a time $\tau>0$, and a graph-neighborhood
$\mathcal U$ of $\bY_0$ in $ D(\mathcal{A})$ such that, for every
$\bY_*\in\mathcal U$, the local solution $\mathcal S(\bY_*)$ constructed from $\bY_*$ exists on
$[0,\tau]$ and is given by the same truncated semigroup:
\[
        \mathcal S(\bY_*)(t)=S_m(t)\bY_*,
        \qquad 0\le t\le\tau .
\]
Moreover, for all $\bY_*^{(1)},\bY_*^{(2)}\in\mathcal U$,
\[
    \sup_{0\le t\le\tau}
    \|\mathcal S(\bY_*^{(1)})(t)- \mathcal S(\bY_*^{(2)})(t)\|_{\bH}
    \le
    e^{\omega(m)\tau}
    \|\bY_*^{(1)}-\bY_*^{(2)}\|_{\bH}.
\]
Consequently,
\[
        S:\mathcal U\to C([0,\tau];\bH)
\]
is continuous when $\mathcal U$ is given the graph topology and
$C([0,\tau];\bH)$ is given the supremum-in-time energy norm.

\end{enumerate}

\end{mytheorem}

\begin{mycorollary}
We have that as a consequence of LSDS, the same pressure recovery but locally in some time interval for $t < \tau$. Namely:
\item If $[\bu_0, \bw_0, \bz_0 ] \in D(\mathcal{A})$, then the solution of \eqref{equation_c} is such that $[\bu, \bw, \bw_t] \in D(\mathcal{A}), p \in L^{2}(\Omega_f)$ for $t \in [0, \tau)$, with pressure $p(t)$ being given by the expression
\begin{equation}
\begin{aligned}
p &= q + c, \\
&\quad \text{where } \begin{aligned}[t]
    q &= \mathcal{L}(\mathcal{P}[ \div(\varepsilon(\bu))  - (\bu \cdot \nabla)\bu]) - \mathcal{L}(\mathcal{P} \mathcal{F}([\bu, \bw])), \\
    c &\equiv \left[ \varepsilon (\bu)\cdot \nu-q \nu \, - \frac{1}{2}(\bu \cdot \nu)\bu - \sigma (\bw)\cdot\nu \,\right]_{\Gamma_s} \cdot \nu.
\end{aligned}
\end{aligned}
\end{equation}
\end{mycorollary}

\noindent \textbf{Remark.} We note that this result is in one respect stronger than merely well-posedness of strong solutions to the FSI system\eqref{eq:fsif1_nl}--\eqref{eq:fsif7_nl} locally in time: there is in addition the local well-posedness for the explicit operator representation~\ref{equation_c} of the PDE (enabled by the new pressure elimination method in Section~\ref{newmethod_nl}), which is  potentially applicable to a mixed FEM in general geometries, and where the space of test functions $\bSigma$ need not be divergence-free.

\subsubsection{Existence of strong solutions}

\begin{mytheorem}[Truncated contraction semigroup generation, see for e.g. Lemma 1.1 in \cite{yoshida1984nonlinear}]
\label{hyp:semigroup}
For each $n>0$, there exists $\omega_m\ge0$ such that
$\mathcal{A}_{m}-\omega_m I$ is hyperdissipative (i.e. maximal dissipative, equivalently $\omega_{m}I - \mathcal{A}_{m}$ is $m$-accretive) in $\bH$.  Hence $\mathcal{A}_{m}$ generates a
nonlinear quasi-contraction semigroup $S_m(t)$ on $\bH$.

For every $\bY_0\in D(\mathcal{A}_m)$, the orbit $\bY_m(t)=S_m(t)\bY_0$ has the stronger properties:
\begin{equation}
\label{YS_2}
        \bY_m(t)\in D(\mathcal{A}_m),
        \qquad t\ge0,
\end{equation}

\begin{equation}
\label{YS_3}
        \bY_m'(t)=\mathcal{A}_{m} \bY_m(t)
        \quad\text{for a.e. }t>0,
\end{equation}
and

\begin{equation}
\label{YS_4}
        \frac{d^+}{dt}\bY_m(t)=\mathcal{A}_{m} \bY_m(t),
        \qquad t\ge0 .
\end{equation}
Moreover the quasi-contraction estimate holds:
\begin{equation}
\label{quasi_contraction}
        \|S_m(t)\bY-S_m(t)\widetilde{\bY}\|_{\bH}
        \leq e^{\omega_mt}\|\bY-\widetilde{\bY}\|_{\bH},
        \qquad t\geq 0,
\end{equation}
and the right graph derivative satisfies the pointwise bound
\begin{equation}
\label{eq:right-graph-bound}
        \|\mathcal{A}_{m} S_m(t)\bY_0\|_{\bH}
        =
        \left\|\frac{d^+}{dt}S_m(t)\bY_0\right\|_{\bH}
        \le
        e^{\omega_mt}\|\mathcal{A}_{m} \bY_0\|_{\bH},
        \qquad t\ge0 .
\end{equation}
\end{mytheorem}

\bigskip 

\begin{mylemma}[Consequences of the truncated semigroup generation]
\label{lem:semigroup-consequences}
Let $\bY_0\in D(\mathcal{A}_m)$ and set $\bY_m(t)=S_m(t)\bY_0$.  Then as a general consequence of quasi-contraction semigroup generation we have:
\begin{equation}
\label{continuity_1}
        \bY_m\in C([0,\infty);\bH),
        \qquad
        \bY_m(t)\in D(\mathcal{A}_m)\quad(t\ge0),
\end{equation}
where recall from \eqref{YS_2},
\begin{equation*}
        \bY_m'(t)=\mathcal{A}_{m} \bY_m(t)
        \quad\text{for a.e. }t>0.
\end{equation*}
In addition,
\begin{equation}
\label{C0_continuity}
        \frac{S_m(h)\bY_0-\bY_0}{h}
        \to
        \mathcal{A}_{m} \bY_0
        \quad\text{in }\bH\quad(h\searrow0),
\end{equation}
and, for each $T>0$,
\begin{equation}
\label{eq:pointwise-graph-bound-on-interval}
        \sup_{0\le t\le T}
        \left(
        \|\bY_m(t)\|_{\bH}
        +
        \|\mathcal{A}_{m} \bY_m(t)\|_{\bH}
        \right)
        <\infty .
\end{equation}
Consequently $\bY_m\in W^{1,\infty}_{\rm loc}([0,\infty);\bH)$.
\end{mylemma}

For the following proof of existence of strong solutions locally in time, we introduce the coupled test space:
\begin{equation}
    \label{coupled}
    \widetilde{\mathcal{V}}=\{[\bv,\bchi]\in \bV\times \bH^1(\Omega_{s}):
    \bv|_{\Gamma_{s}}=\bchi|_{\Gamma_{s}}\},
\end{equation}
which will be used in Lemma~\ref{prop:bridge} below.

\bigskip

\begin{mylemma}[Coupled identity for the truncated domain]
\label{prop:bridge}
Let $\bY=[\bu,\bw,\bz]\in D(\mathcal{A}_m)$, and $\mathcal{A}_{m} \bY=[\bbf,\bz,\bg] \in \bH$, we have for every $[\bv,\bchi]\in\widetilde{\mathcal{V}}$ the coupled test space, that:
\begin{equation}
\label{eq:coupled-identity-static}
\begin{split}
    (\bbf,\bv)_{\Omega_{f}}
    &+(\varepsilon(\bu), \varepsilon(\bv))_{\Omega_f}
    +\Psi_{m}(\bu)b(\bu,\bu,\bv) +(\bg,\bchi)_{\Omega_{s}}  \\&+(\bw,\bchi) + (\sigma(\bw), \varepsilon(\bchi))_{\Omega_s}=0,
\end{split}
\end{equation}
and also we have this holds for the un-truncated $\mathcal{A}$ with $\Psi_{m}(\bu) = 1$.
\end{mylemma}

\begin{proof}
For simplicity of exposition we show this for the truncated operator, so the un-truncated case is just with $\Psi_m=1$. If we consider $\mathcal{A}_{m} \bY=[\bbf,\bz,\bg]$, by definition of the domain $D(\mathcal{A}_{m})$ we have:
\begin{equation}
        \bbf-\div\varepsilon(\bu)
        +\Psi_{m}(\bu)(\bu\cdot\nabla)\bu
        +\nabla p = 0 .
\end{equation}
Then integration by parts gives:
\begin{equation}
\label{eq:fluid-green-expanded}
\begin{split}
0
&=
        (\bbf,\bv)_{\Omega_f}
        +
        (\varepsilon(\bu),\varepsilon(\bv))_{\Omega_f}
        +
        \Psi_{m}(\bu)b(\bu,\bu,\bv)
        \\
&\qquad
        -
        \langle
        \varepsilon(\bu)\cdot\nu-p\nu
        -\Psi_{m}(\bu)\frac12(\bu\cdot\nu)\bu
        , \bv|_{\Gamma_s} \rangle_{\Gamma_s}.
\end{split}
\end{equation}
Similarly for $\bg=\operatorname{div}\sigma(\bw)-\bw$, testing with every $\bchi\in \bH^1(\Omega_s)$ and integration by parts, followed by adding with \eqref{eq:fluid-green-expanded} gives the desired identity.
\end{proof}

\bigskip

\begin{myproposition}
\label{lem:local-V-bound}
For each fixed truncation index $m$, for any $\bY_0 \in D(\mathcal{A}_m)$, with $\bY_{m}(t)=S_{m}(t)\bY_0=[\bu_{m}(t),\bw_{m}(t),\bz_{m}(t)]$, we have for every $T>0$,
\begin{equation}
\label{eq:local-V-bound}
    \sup_{0\le t\le T}\|\bu_{m}(t)\|_{1,\Omega_f}<\infty .
\end{equation}
\end{myproposition}

\begin{proof}
We write $\mathcal{A}_{m} \bY_{m}(t)=[\bbf_{m}(t),\bz_{m}(t),\bg_{m}(t)]$, and we have from Theorem~\ref{hyp:semigroup}, that $\bY_{m}(t)\in D(\mathcal{A}_m)$ for every $t\geq 0$.  Hence for each $t \geq 0$, Lemma~\ref{prop:bridge} applies to $\bY_{m}(t)$ for
every $t\geq 0$.  Choose the coupled test pair
\[
        [\bv,\bchi]=[\bu_m(t),\bz_m(t)],
\]
which is admissible since we are using the fact that $\bu_m(t)\in \bV$, $\bz_m(t)\in \bH^1(\Omega_s)$, and $\bz_m(t)|_{\Gamma_s}=\bu_m(t)|_{\Gamma_s}$ from the definition of $D(\mathcal{A}_m)$.
The coupled identity~\eqref{eq:coupled-identity-static} and skew cancellation of $b(\bu_m,\bu_m,\bu_m)=0$ gives:
\begin{equation}
\begin{split}
        \|\bu_m\|_{1,\Omega_f}^2
        &=
        (\varepsilon(\bu_m),\varepsilon(\bu_m))_{\Omega_f}
        \\
        &\le
        \|\bbf_m\|_{\bZ_2}\|\bu_m\|_{\bZ_2}
        +
        \|\bg_m\|_{0, \Omega_s}\|\bz_m\|_{0, \Omega_s}
        +
        C\|\bw_m\|_{1,\Omega_s}\|\bz_m\|_{1,\Omega_s}.
\end{split}
\end{equation}
We note $\bY_m=[\bu_m,\bw_m,\bz_m]$ and $\mathcal{A}_{m} \bY_m=[\bbf_m,\bz_m,\bg_m]$ control all of the RHS terms.  Then using \eqref{eq:pointwise-graph-bound-on-interval}, the right-hand side is bounded uniformly for $0\le t\le T$, giving \eqref{eq:local-V-bound}.
\end{proof}

\begin{mydefinition}[Fractional-continuity]
A LSDS is called \textit{fractional-continuous} if, for every
$t_0\in[0,\tau)$,
\[
        \bu\in C([0,T];D(\Lambda^\theta))
        \qquad\text{for every }0<\theta<1/2,
\]
and in particular for $\theta = \gamma$ (e.g., $\gamma = 3/8$),
\[
        \Lambda^{\gamma}\bu(t)\to \Lambda^{\gamma}\bu(t_0)
        \quad\text{in }\bZ_2
        \quad\text{as }t\searrow t_0 .
\]
\end{mydefinition}

\bigskip

\paragraph{Existence of LSDS.}
Choose $m$ sufficiently large so that $\|\Lambda^{\gamma}\bu_0\|_{\bZ_2}<m/4$, and we have $\bY_0\in D(\mathcal{A}_{m})$ by definition of the truncated domain. Let $\bY_m(t)=S_m(t)\bY_0$, and we have by Theorem~\ref{hyp:semigroup} that:
\[
    \bY_m'(t)=\mathcal{A}_{m} \bY_m(t)
    \quad\text{in }\bH\text{ for a.e. }t>0,
\]
and $\bY_m(t)\in D(\mathcal{A}_{m})$. Note $\Psi_{m}(\bu_0) = 1$. We apply Theorem~\ref{hyp:semigroup} again to get:
\begin{equation}
    \bu_m(t)\to \bu_0
    \quad\text{in }\bZ_2\quad(t\searrow0).
\end{equation}
Then apply Proposition~\ref{lem:local-V-bound}, and we can choose one such $T > 0$. Since $\bu_0\in \bV \subset \bZ_{1}=D(\Lambda^{1/2})$, $\|\bu_0\|_{1, \Omega_f} = \|\Lambda^{1/2}\bu_0\|_{\bZ_2}$ is bounded for $0 \leq t \leq T$. Then we have:
\begin{equation}
\label{fractional_bound_1}
\begin{split}
    \|\Lambda^{1/2}(\bu_m(t)-\bu_0)\|_{\bZ_2}
    &\le
    \|\Lambda^{1/2}\bu_m(t)\|_{\bZ_2}
    +
    \|\Lambda^{1/2}\bu_0\|_{\bZ_2}  \\
    &\le
    K_T+\|\bu_0\|_{1,\Omega_f},
\end{split}
\end{equation}
and consequently $\|\Lambda^{1/2}(\bu_{m}(t) - \bu_0)\|_{\bZ_2}^{2\gamma}$ is bounded uniformly for $0 \leq t \leq T$. Then we can apply the above uniform bound \eqref{fractional_bound_1}, the fractional interpolation (moment) inequality $\|\Lambda^{\gamma}\bv\|_{\bZ_2} \leq C \|\bv\|_{\bZ_2}^{1 - 2\gamma} \|\Lambda^{1/2}\bv\|_{\bZ_2}^{2\gamma}$ (see Theorem 37.6 in \cite{sell2002dynamics}) and also the continuity property \eqref{continuity_1} to get:
\[
\begin{aligned}
    \|\Lambda^{\gamma}(\bu_m(t)-\bu_0)\|_{\bZ_2}
    &\le
    C
    \|\bu_m(t)-\bu_0\|_{\bZ_2}^{1 - 2\gamma}
    \|\Lambda^{1/2}(\bu_m(t)-\bu_0)\|_{\bZ_2}^{2\gamma}  \\
    &\le
    C_T
    \|\bu_m(t)-\bu_0\|_{\bZ_2}^{1 - 2\gamma}
    \longrightarrow 0,
\end{aligned}
\]
as $t\searrow0$. Thus we have $\|\Lambda^{\gamma}\bu_m(t)\|_{\bZ_2} \to \|\Lambda^{\gamma}\bu_0\|_{\bZ_2}$ and, after choosing $0<\tau_m\le T$ sufficiently small,
\begin{equation}
    \|\Lambda^{\gamma}\bu_m(t)\|_{\bZ_2}<m/2,
    \qquad 0\le t\le\tau_m.
\end{equation}
Consequently there exists $\tau>0$ such that $\Psi_m(\bu_m(t))=1$ for $0\le t\le\tau$. Hence we have $\bY_m(t)\in D(\mathcal{A})$ and  $\mathcal{A}\bY_m(t)=\mathcal{A}_{m} \bY_m(t)$
for $0\le t\le\tau$, giving \eqref{wp_stronger_2}.  Therefore
\begin{equation}
    \bY_m'(t)=\mathcal{A} \bY_m(t)
    \quad\text{in }\bH\text{ for a.e. }0<t<\tau,
\end{equation}
thus giving \eqref{equation_c}. Set $\bY=\bY_m|_{[0,\tau]}$, and use Theorem \ref{hyp:semigroup} and we get \eqref{wp_stronger_1}.

The fractional continuity in \eqref{wp_stronger_3} and \eqref{wp_stronger_4} is an automatic consequence of Lemma \ref{lem:auto-cutoff-continuity} below. Then taking $\theta=\gamma$ gives \eqref{wp_stronger_4}.

\subsubsection{Uniqueness and continuous dependence on data}

\begin{mylemma}[Automatic fractional-continuity for LSDS]
\label{lem:auto-cutoff-continuity}
Let $\bY=[\bu,\bw,\bz]$ be a LSDS of the untruncated
problem on $[0,T]$, in the sense of Definition~\ref{def:strong-graph-solution}. Then, for every
$T\in(0,\tau)$,
\begin{equation}
\label{cont_pointwise_sup}
        \bu\in C([0,T];D(\Lambda^\theta)),
        \qquad\text{for every }0<\theta<1/2.
\end{equation}
Equivalently, $\bu\in C_{loc}([0,\tau);D(\Lambda^\theta))$, for $0<\theta<1/2$. In particular, for every $t_0\in[0,\tau)$,
\[
        \Lambda^{\gamma}\bu(t)\to \Lambda^{\gamma}\bu(t_0)
        \quad\text{in }\bZ_2
        \quad\text{as }t\to t_0 .
\]
\end{mylemma}

\begin{proof}

Fix $T\in(0,\tau)$.  By the definition of LSDS, $\bY\in W^{1,\infty}(0,T;\bH)\cap C([0,T];\bH),$ and $\bY_t=\mathcal{A} \bY$ for a.e. $t\in(0,T)$. Let $E\subset(0,T)$ be the full-measure set on which $\bY(t)\in D(\mathcal{A})$ and $\bY_t(t)=\mathcal{A} \bY(t)$. For $t\in E$, write $\mathcal{A} \bY(t)=[\bbf(t),\bz(t),\bg(t)]=\bY_t(t)$. Note since $\bY(t)\in D(\mathcal{A})$, we have $\bu(t)\in \bV,$ $\bz(t)\in \bH^1(\Omega_s)$, $\bz(t)|_{\Gamma_s}=\bu(t)|_{\Gamma_s}$. Then just as for the proof of Proposition~\ref{lem:local-V-bound}, we have by testing:
\begin{equation}
        \|\bu(t)\|_{1,\Omega_f}^2
        \leq 
        \|\bbf(t)\|_{\bZ_2}\|\bu(t)\|_{\bZ_2}
        +
        \|\bg(t)\|_{0, \Omega_s}\|\bz(t)\|_{0, \Omega_s}
        +
        C\|\bw(t)\|_{1,\Omega_s}\|\bz(t)\|_{1,\Omega_s},
\end{equation}
for a.e. $t\in(0,T)$. Then recall by the definition of LSDS that $\bY\in C([0,T];\bH)$ and $\bY_t\in L^\infty(0,T;\bH)$, the right-hand
side is essentially bounded, giving $\bu\in L^\infty(0,T;\bV)$. For this pointwise sup bound first fix $t_0\in[0,T]$.  Since the set $E$ on which the bound holds is full measure, choose a sequence $t_k\in E$, $t_k\to t_0$ such that
\[
        \|\bu(t_k)\|_\bV\le K+\frac1k ,
\]
where $\{\bu(t_k)\}$ is bounded in $\bV$.  Then pass to a subsequence to get is $\bv\in \bV$ such that $\bu(t_k)\rightharpoonup \bv$ weakly in $\bV$. Then using the continuous embedding $\bV\hookrightarrow \bZ_2$, we have $\bu(t_k) \rightharpoonup \bv$ also in $\bZ_2$. On the other hand, the $\bH$-continuity of $\bY$ gives $\bu(t_k)\to \bu(t_0)$ strongly in $\bZ_2$. The weak $\bZ_2$-limit and the strong $\bZ_2$-limit agree, hence $\bv=\bu(t_0)$, and therefore $\bu(t_0)\in \bV$. We then use the fact that the $\bV$-norm is weakly lower semicontinuous, and since $t_0\in[0,T]$ was arbitrary, we obtain the stronger pointwise bound
\begin{equation}
        \sup_{0\le t\le T}\|\bu(t)\|_\bV\le K<\infty .
\end{equation}
Now let $t\to t_0$, and using $\bY\in C([0,T];\bH)$, we note that $\bu(t)\to \bu(t_0)$ in $\bZ_2$. For $0<\theta<1/2$, interpolation (moment inequality) gives
\begin{equation}
\begin{split}
        \|\Lambda^\theta(\bu(t)-\bu(t_0))\|_{\bZ_2}
        &\le
        C
        \|\bu(t)-\bu(t_0)\|_{\bZ_2}^{1-2\theta}
        \|\Lambda^{1/2}(\bu(t)-\bu(t_0))\|_{\bZ_2}^{2\theta}.
\end{split}
\end{equation}
Then use the fact that $\bu$ is bounded in $\bV$ to get that $\|\Lambda^{1/2}(\bu(t) - \bu(t_0))\|_{\bZ_2}^{2\theta} \leq C_0$. Hence in total $\Lambda^\theta(\bu(t)-\bu(t_0))\to0$ in $\bZ_2$ (with e.g. $\theta=3/8$ giving the desired fractional-continuity).
\end{proof}

\paragraph{Local uniqueness in the class LSDS.}

Fix $T\in(0,\tau_c)$.  It suffices to prove that $\bY(t)=\widetilde \bY(t)$ for $0\le t\le T,$ since $T<\tau_c$ is arbitrary.  By Definition~\ref{def:strong-graph-solution} of LSDS, $\bY,\widetilde \bY\in W^{1,\infty}(0,T;\bH)$. By Lemma~\ref{lem:auto-cutoff-continuity}, both $\bu$ and $\widetilde \bu$
are continuous in $D(\Lambda^{\gamma})$ at $t=0$.

Now we define:
\[
        \mathcal I
        :=
        \Bigl\{s\in[0,T]:
        \bY(t)=\widetilde \bY(t)\text{ for every }0\le t\le s\Bigr\},
\]
and note that $0\in\mathcal I$.  We first show that if $s_0\in\mathcal I$ and
$s_0<T$, then equality extends a little past $s_0$, which we refer to as `right extension'.  Since
$\bY(s_0)=\widetilde \bY(s_0)$, we have $\bu(s_0)=\widetilde \bu(s_0)$. Choose $m$ so large
that $\|\Lambda^{\gamma}\bu_0\|_{\bZ_2}<m/4$. By the continuity of $\bu$ and $\widetilde \bu$ in $D(\Lambda^{\gamma})$, there
exists $\delta>0$, with $s_0+\delta\le T$, such that
\[
        \|\Lambda^{\gamma}\bu(t)\|_{\bZ_2}<m/2,
        \qquad
        \|\Lambda^{\gamma}\widetilde \bu(t)\|_{\bZ_2}<m/2
\]
for $s_0\le t\le s_0+\delta$.  Hence both solutions are inactive for the same
cutoff level $m$ on $[s_0,s_0+\delta]$.

Thus both solutions solve the same truncated
equation a.e. on $(s_0,s_0+\delta)$, namely $\bY_t=\mathcal{A}_{m} \bY$, and $\widetilde \bY_t=\mathcal{A}_{m}\widetilde \bY$.

Since $\bY,\widetilde \bY\in W^{1,\infty}(0,T;\bH)$, giving absolute continuity of the function $t\mapsto \|\bY(t)-\widetilde \bY(t)\|_{\bH}^2$ on $[s_0,s_0+\delta]$, we obtain for a.e. $t\in(s_0,s_0+\delta)$,
\begin{equation}
\begin{split}
        \frac12\frac{d}{dt}\|\bY(t)-\widetilde \bY(t)\|_{\bH}^2
        &=
        (\mathcal{A}_{m} \bY(t)-\mathcal{A}_{m}\widetilde \bY(t),
        \bY(t)-\widetilde \bY(t))_{\bH}  \\
        &\le
        \omega_m\|\bY(t)-\widetilde \bY(t)\|_{\bH}^2.
\end{split}
\end{equation}
Gronwall's inequality gives
\begin{equation}
        \|\bY(t)-\widetilde \bY(t)\|_{\bH}^2
        \le
        e^{2\omega_mt}\|\bY(0)-\widetilde \bY(0)\|_{\bH}^2=0.
\end{equation}
for $s_0\le t\le s_0+\delta$.  Hence $\bY(t)=\widetilde \bY(t)$, for all $t$ in $[s_0, s_0+\delta]$. Thus we have right extension from every point $s_0$ of $\mathcal I$ which is strictly smaller than $T$.

Now set
\[
        s_*:=\sup\mathcal I.
\]
We have by contradiction that $s_*=T$: suppose otherwise that $s_*<T$, then by the definition of the supremum
there are points $s_m\in\mathcal I$ with $s_m\nearrow s_*$.  Hence
$\bY(t)=\widetilde \bY(t)$ for every $0\le t<s_*$.  Since
$\bY,\widetilde \bY\in C([0,T];\bH)$, it follows that
$\bY(s_*)=\widetilde \bY(s_*)$, and therefore $s_*\in\mathcal I$.  The
right-extension argument applied at $s_0=s_*$ then gives the contradiction, and so we have $s_*=T$.

Consequently since $T\in(0,\tau_c)$ was arbitrary, we also conclude that $\bY(t)=\widetilde \bY(t)$,
for $0\le t<\tau_c$. This is the conclusion of Theorem~\ref{thm:local-wellposedness}(ii).

\paragraph{Local continuous dependence in the energy norm.}
Choose $m$ so large that
\[
    \|\Lambda^{\gamma}\bu_0\|_{\bZ_2}<m/8.
\]
Recall that
\[
        d_{\mathcal{A}}(\bY,\widetilde \bY)
        =
        \|\bY-\widetilde \bY\|_{\bH}
        +
        \|\mathcal{A} \bY-\mathcal{A} \widetilde \bY\|_{\bH}.
\]
We first claim that $\bY_k\to \bY_0$ in $d_{\mathcal{A}}$ implies $\Lambda^{\gamma}\bu_k\to \Lambda^{\gamma}\bu_0$ in $\bZ_2$. This follows from the same steps as in the proof of Lemma~\ref{lem:auto-cutoff-continuity}, since this corresponds to the case where $t \to t_0$ and so $\bu(t) \to \bu(t_0)$, except for $\bY_k\to \bY_0$. The neighborhood $\mathcal U_0$ exists as follows. Since $\|\Lambda^{\gamma}\bu_0\|_{\bZ_2}<m/8$,
there exists $\delta_1>0$ such that $d_{\mathcal{A}}(\bY,\bY_0)<\delta_1$ implies $\|\Lambda^{\gamma}\bu\|_{\bZ_2}<m/4$.
Next choose $\delta_2>0$ small enough that $d_{\mathcal{A}}(\bY,\bY_0)<\delta_2$ implies $\|\bY\|_{\bH}+\|\mathcal{A} \bY\|_{\bH}\le R$ for some fixed constant $R>0$. Then set
\[
        \mathcal U_0
        =
        \{\bY\in D(\mathcal{A}):
        d_{\mathcal{A}}(\bY,\bY_0)<\delta\},
        \qquad
        \delta:=\min\{\delta_1,\delta_2\}.
\]
Then, for every $\bY=[\bu,\bw,\bz]\in\mathcal U_0$, $\|\Lambda^{\gamma}\bu\|_{\bZ_2}<m/4$ and
\begin{equation}
\label{cts_dep_bdd}
        \|\bY\|_{\bH}+\|\mathcal{A} \bY\|_{\bH}\le R.
\end{equation}
In particular, $\Psi_m(\bu)=1$ on $\mathcal U_0$.  Hence
we have: $\bY\in D(\mathcal{A}_{m})$ and $\mathcal{A}_{m} \bY=\mathcal{A} \bY$, and therefore
\begin{equation}
        \|\bY\|_{\bH}+\|\mathcal{A}_{m} \bY\|_{\bH}\le R,
        \qquad
        \bY\in\mathcal U_0.
\end{equation}

Let $\bY_*=[\bu_*,\bw_*,\bz_*]\in\mathcal U_0$, and write $S_m(t)\bY_*=[\bu_m(t),\bw_m(t),\bz_m(t)]$.
By the right-graph derivative estimate \eqref{eq:right-graph-bound} of Theorem~\ref{hyp:semigroup} combined with \eqref{cts_dep_bdd},
\begin{equation}
        \|\mathcal{A}_{m} S_m(t)\bY_*\|_{\bH}
        \le
        e^{\omega(m)t}\|\mathcal{A}_{m} \bY_*\|_{\bH}
        \le
        e^{\omega(m)}R,
        \qquad 0\le t\le1.
\end{equation}
Next, since $\mathbf{0}\in D(\mathcal{A}_{m})$ and $\mathcal{A}_{m} \mathbf{0}=\mathbf{0}$, the constant curve
$\bY(t)\equiv\mathbf{0}$ is the truncated strong orbit from $\mathbf{0}$.  Hence $S_m(t)\mathbf{0}=\mathbf{0}$.
Applying the quasi-contraction estimate \eqref{quasi_contraction} with $\widetilde \bY=\mathbf{0}$, and using \eqref{cts_dep_bdd} gives
\begin{equation}
        \|S_m(t)\bY_*\|_{\bH}
        =
        \|S_m(t)\bY_*-S_m(t)\mathbf{0}\|_{\bH}
        \le
        e^{\omega_m t}\|\bY_*\|_{\bH}
        \le
        e^{\omega_m}R,
        \qquad 0\le t\le1.
\end{equation}
Applying the estimate \eqref{eq:local-V-bound} of Proposition~\ref{lem:local-V-bound} gives the truncated graph orbit $s\mapsto S_m(s)\bY_*$ belongs to $W^{1,\infty}(0,1;\bH)$, in particular 
\begin{equation}
        \|S_{m}(t)\bY_{*}\|_{\bH} + \|\mathcal{A}_{m}S_{m}(t)\bY_{*} \|_{\bH} + \|\bu_{m}(t)\|_{1, \Omega_f} \leq C_{m, R}
\end{equation}
and
\begin{equation}
        \frac{d}{ds}S_m(s)\bY_*
        =
        \mathcal{A}_{m} S_m(s)\bY_*
        \quad\text{for a.e. }s\in(0,1).
\end{equation}
Hence by applying the fundamental theorem of calculus (for Bochner absolutely continuous functions), taking the fluid component, and using the continuity of the projection $[\bu,\bw,\bz]\mapsto \bu$ from $\bH$ to $\bZ_2$, we get
\begin{equation}
        \|\bu_m(t)-\bu_*\|_{\bZ_2}
        \le
        \|S_m(t)\bY_*-\bY_*\|_{\bH}
        \le
        C_{m,R}t,
        \qquad 0\le t\le1.
\end{equation}
Consequently since both $\bu_m(t)$ and $\bu_*$ are uniformly bounded in $\bV$, interpolation
gives
\begin{equation}
\begin{aligned}
        \|\Lambda^{\gamma}(\bu_m(t)-\bu_*)\|_{\bZ_2}
        &\le
        C
        \|\bu_m(t)-\bu_*\|_{\bZ_2}^{1 - 2\gamma}
        \|\Lambda^{1/2}(\bu_m(t)-\bu_*)\|_{\bZ_2}^{2\gamma}  \\
        &\le
        C_{m,R}t^{1 - 2\gamma}.
\end{aligned}
\end{equation}
Choose $0<\tau\le1$ so small that $C_{m,R}\tau^{1 - 2\gamma}<m/4$. Then, for every $\bY_*=[\bu_*,\bw_*,\bz_*]\in\mathcal U_0$ and every
$0\le t\le\tau$,
\begin{equation}
\begin{aligned}
        \|\Lambda^{\gamma}\bu_m(t)\|_{\bZ_2}
        &\le
        \|\Lambda^{\gamma}\bu_*\|_{\bZ_2}
        +
        \|\Lambda^{\gamma}(\bu_m(t)-\bu_*)\|_{\bZ_2} \\
        &< m/4+m/4=m/2.
\end{aligned}
\end{equation}
Therefore the truncation is inactive with $\Psi_{m}(\bu_{m}) = 1$ for every datum in $\mathcal U_0$ on the
common time interval $[0,\tau]$.  Hence all corresponding local untruncated
solutions are produced by the same $n$-truncated semigroup:
$\mathcal S(\bY_*)(t)=S_m(t)\bY_*$, for $0\le t\le\tau$.

Now let $\bY_*^{(1)},\bY_*^{(2)}\in\mathcal U_0$. Then we have the semigroup estimate gives
\begin{equation}
        \|\mathcal S(\bY_*^{(1)})(t)-\mathcal S(\bY_*^{(2)})(t)\|_{\bH}
        \le
        e^{\omega(m)t}
        \|\bY_*^{(1)}-\bY_*^{(2)}\|_{\bH},
        \qquad 0\le t\le\tau.
\end{equation}
Taking the supremum over $0\le t\le\tau$ and setting $\mathcal U=\mathcal U_0$ gives the conclusion of Theorem~\ref{thm:local-wellposedness}(iii).

\appendix
\newcounter{appendixchapter}
\setcounter{appendixchapter}{5}
\renewcommand{\theequation}{\theappendixchapter.\arabic{equation}}

\section{\texorpdfstring{Appendix: Proof of dissipativity for \eqref{truncatedPDE}}{Proof of dissipativity}}
\label{appendix:dissipativity_proof}

Recall that $\mathcal{A}_m-\omega I$ is dissipative (equivalently: $\mathcal{A}_m$ is $\omega$-dissipative) if
\begin{equation}\label{eq:dissipativity_convention}
  \left(
  (\mathcal{A}_m-\omega I)\bY_1-(\mathcal{A}_m-\omega I)\bY_2,
  \bY_1-\bY_2
  \right)_{\bH}\le 0,
\end{equation}
for all $\bY_1,\bY_2\in D(\mathcal{A}_m)$.  Equivalently,
$\omega I-\mathcal{A}_m$ is accretive. The following proof is the same as in \cite{barbu2007existence}, but is displayed for completeness. Specifically the $\omega$-dissipativity consists in the fact that for each fixed $m$, there exists $\omega_m\ge0$ such that $\mathcal{A}_m-\omega_m I$ is dissipative on $\bH$.

Let
\[
  \begin{bmatrix}\bu_i\\ \bw_i\\ \bz_i\end{bmatrix} \in D(\mathcal{A}_m),
  \qquad i=1,2,
\]
and write
\[
  \mathcal{A}_m\begin{bmatrix}\bu_i\\ \bw_i\\ \bz_i\end{bmatrix}= \begin{bmatrix}\bu_{i,t}\\ \bz_i\\ \bz_{i,t}\end{bmatrix}.
\]
Following the notation of the usual $\omega$-dissipativity computation, put
\begin{equation}\label{eq:difference_notation}
  \bu=\bu_1-\bu_2,
  \qquad
  \bw=\bw_1-\bw_2,
  \qquad
  \bz=\bz_1-\bz_2.
\end{equation}
Since each state satisfies the interface condition $\bu_i=\bz_i$ on
$\Gamma_s$, we have
\begin{equation}\label{eq:uztrace}
  \bu=\bz
  \quad\text{on }\Gamma_s.
\end{equation} 

We have the following variational identity for the
first component of $\mathcal{A}_m$: for every $\bv\in \bV$,
\begin{equation}\label{eq:fluid_component_identity}
  \left(\bu_{i,t},\bv\right)_{\Omega_f}
  =
  -\left(\varepsilon(\bu_i),\varepsilon(\bv)\right)_{\Omega_f}
  -
  \left\langle \bB_m(\bu_i),\bv\right\rangle
  +
  \left\langle \sigma(\bw_i)\cdot\nu,\bv\right\rangle_{\Gamma_s}.
\end{equation}
This identity is obtained by multiplying the strong fluid equation by $\bv$,
integrating by parts over $\Omega_f$, using $\div \bv=0$, using
$\bv=0$ on $\Gamma_f$, and substituting the interface stress condition.

Then for the total operator, we have:
\[
  \mathcal{A}_m\begin{bmatrix}\bu_1\\ \bw_1\\ \bz_1\end{bmatrix}-\mathcal{A}_m\begin{bmatrix}\bu_2\\ \bw_2\\ \bz_2\end{bmatrix}
  =
   \begin{bmatrix}\bu_{1,t}-\bu_{2,t}\\ \bz\\ \bz_{1,t}-\bz_{2,t}\end{bmatrix},
\]
and from the definition of the $\bH$-inner product,
\begin{equation}\label{eq:energy_inner_product}
  \begin{aligned}
  &\left(
  \mathcal{A}_m\begin{bmatrix}\bu_1\\ \bw_1\\ \bz_1\end{bmatrix}-\mathcal{A}_m\begin{bmatrix}\bu_2\\ \bw_2\\ \bz_2\end{bmatrix},
  \begin{bmatrix}\bu\\ \bw\\ \bz\end{bmatrix}
  \right)_{\bH}
  \\
  &\quad =
  \left(\bu_{1,t}-\bu_{2,t},\bu\right)_{\Omega_f}
  +
  \left(\bz,\bw\right)_{\Omega_s}
  +
  \left(\sigma(\bz),\varepsilon(\bw)\right)_{\Omega_s}
  +
  \left(\bz_{1,t}-\bz_{2,t},\bz\right)_{\Omega_s}.
  \end{aligned}
\end{equation}
We now note some other identities. Using \eqref{eq:fluid_component_identity} with $\bv=\bu$, we get
\begin{equation*}\label{eq:fluid_difference_identity}
  \begin{aligned}
  \left(\bu_{1,t}-\bu_{2,t},\bu\right)_{\Omega_f}
  &=
  -\left(\varepsilon(\bu_1)-\varepsilon(\bu_2),\varepsilon(\bu)\right)_{\Omega_f}
  -
  \left\langle \bB_m(\bu_1)-\bB_m(\bu_2),\bu\right\rangle
  \\
  &\qquad
  +
  \left\langle \sigma(\bw_1)\nu-\sigma(\bw_2)\cdot\nu,\bu\right\rangle_{\Gamma_s}.
  \end{aligned}
\end{equation*}
Since
\[
  \varepsilon(\bu_1)-\varepsilon(\bu_2)=\varepsilon(\bu),
  \qquad
  \sigma(\bw_1)-\sigma(\bw_2)=\sigma(\bw),
\]
this becomes
\begin{equation}\label{eq:omegafluid}
  \left(\bu_{1,t}-\bu_{2,t},\bu\right)_{\Omega_f}
  =
  -\|\bu\|_{1,\Omega_f}^2
  -
  \left\langle \bB_m(\bu_1)-\bB_m(\bu_2),\bu\right\rangle
  +
  \left\langle \sigma(\bw)\cdot\nu,\bu\right\rangle_{\Gamma_s}.
\end{equation}

For the structural component,
\begin{equation}\label{eq:zt_difference}
  \bz_{1,t}-\bz_{2,t}
  =
  \div\sigma(\bw)-\bw.
\end{equation}
Since $\nu$ is outward from the fluid, the outward normal to the solid is $-\nu$.  Therefore Green's identity on $\Omega_s$ gives
\begin{equation}\label{eq:solid_green_fluid_normal}
  \left(\div\sigma(\bw),\bz\right)_{\Omega_s}
  =
  -\left(\sigma(\bw),\varepsilon(\bz)\right)_{\Omega_s}
  -
  \left\langle \sigma(\bw)\cdot \nu,\bz\right\rangle_{\Gamma_s}.
\end{equation}
Combining \eqref{eq:zt_difference} and \eqref{eq:solid_green_fluid_normal},
we obtain
\begin{equation}\label{eq:omegasolid}
  \left(\bz_{1,t}-\bz_{2,t},\bz\right)_{\Omega_s}
  =
  -\left(\sigma(\bw),\varepsilon(\bz)\right)_{\Omega_s}
  -
  \left\langle \sigma(\bw)\cdot\nu,\bz\right\rangle_{\Gamma_s}
  -
  \left(\bw,\bz\right)_{\Omega_s}.
\end{equation}

Now substituting the identities \eqref{eq:omegafluid} and \eqref{eq:omegasolid} into the $\bH$-inner product
\eqref{eq:energy_inner_product}, we find
\begin{equation*}\label{eq:before_cancellations}
  \begin{aligned}
  &\left(
  \mathcal{A}_m\begin{bmatrix}\bu_1\\ \bw_1\\ \bz_1\end{bmatrix}-\mathcal{A}_m\begin{bmatrix}\bu_2\\ \bw_2\\ \bz_2\end{bmatrix},
  \begin{bmatrix}\bu\\ \bw\\ \bz\end{bmatrix}
  \right)_{\bH}
  \\
  &=
  -\|\bu\|_{1,\Omega_f}^2
  -
  \left\langle \bB_m(\bu_1)-\bB_m(\bu_2),\bu\right\rangle
  +
  \left\langle \sigma(\bw)\cdot\nu,\bu\right\rangle_{\Gamma_s}
  \\
  &\qquad
  +
  \left(\bz,\bw\right)_{\Omega_s}
  +
  \left(\sigma(\bz),\varepsilon(\bw)\right)_{\Omega_s}
  -
  \left(\sigma(\bw),\varepsilon(\bz)\right)_{\Omega_s}
  -
  \left\langle \sigma(\bw)\cdot\nu,\bz\right\rangle_{\Gamma_s}
  -
  \left(\bw,\bz\right)_{\Omega_s}.
  \end{aligned}
\end{equation*}
Cancellation of terms and use of \eqref{eq:Bn_estimate} (see Appendix~\ref{appendix:dissip_bound} for the proof adapted to our truncation) then gives:
\begin{equation}\label{eq:keyidentity}
\begin{split}
  \left(
  \mathcal{A}_m\begin{bmatrix}\bu_1\\ \bw_1\\ \bz_1\end{bmatrix}-\mathcal{A}_m\begin{bmatrix}\bu_2\\ \bw_2\\ \bz_2\end{bmatrix},
  \begin{bmatrix}\bu\\ \bw\\ \bz\end{bmatrix}
  \right)_{\bH}
  &=
  -\|\bu\|_{1,\Omega_f}^2
  -
  \left\langle \bB_m(\bu_1)-\bB_m(\bu_2),\bu\right\rangle
  \\
  &\le
  -(1-\varepsilon)\|\bu\|_{1,\Omega_f}^2
  +
  C_{\varepsilon,m}\|\bu\|_{0,\Omega_f}^2.
\end{split}
\end{equation}
Choose $0<\varepsilon<1$, and then choose
\begin{equation*}\label{eq:omega_choice}
  \omega_m\ge C_{\varepsilon,m}.
\end{equation*}
Then
\begin{equation*}\label{eq:shifted_estimate_1}
  \begin{aligned}
  &\left(
  (\mathcal{A}_m-\omega_m I)\begin{bmatrix}\bu_1\\ \bw_1\\ \bz_1\end{bmatrix}
  -
  (\mathcal{A}_m-\omega_m I)\begin{bmatrix}\bu_2\\ \bw_2\\ \bz_2\end{bmatrix},
  \begin{bmatrix}\bu\\ \bw\\ \bz\end{bmatrix}
  \right)_{\bH}
  \\
  &=
  \left(
  \mathcal{A}_m\begin{bmatrix}\bu_1\\ \bw_1\\ \bz_1\end{bmatrix}-\mathcal{A}_m\begin{bmatrix}\bu_2\\ \bw_2\\ \bz_2\end{bmatrix},
  \begin{bmatrix}\bu\\ \bw\\ \bz\end{bmatrix}
  \right)_{\bH}
  -
  \omega_m\left\|\begin{bmatrix}\bu\\ \bw\\ \bz\end{bmatrix}\right\|_{\mathbb \bH}^2
  \\
  &\le
  -(1-\varepsilon)\|\bu\|_{1,\Omega_f}^2
  +
  C_{\varepsilon,m}\|\bu\|_{0,\Omega_f}^2
  -
  \omega_m\left\|\begin{bmatrix}\bu\\ \bw\\ \bz\end{bmatrix}\right\|_{\mathbb \bH}^2.
  \end{aligned}
\end{equation*}
Since
\begin{equation*}\label{eq:H_norm_dominates_fluid}
  \left\|\begin{bmatrix}\bu\\ \bw\\ \bz\end{bmatrix}\right\|_{\mathbb \bH}^2
  =
  \|\bu\|_{0,\Omega_f}^2
  +
  \|\bw\|_{0,\Omega_s}^2
  +
  \left(\sigma(\bw),\varepsilon(\bw)\right)_{\Omega_s}
  +
  \|\bz\|_{0,\Omega_s}^2
  \ge
  \|\bu\|_{0,\Omega_f}^2,
\end{equation*}
we get
\begin{equation}\label{eq:shifted_estimate_2}
  \begin{aligned}
  &\left(
  (\mathcal{A}_m-\omega_m I)\begin{bmatrix}\bu_1\\ \bw_1\\ \bz_1\end{bmatrix}
  -
  (\mathcal{A}_m-\omega_m I)\begin{bmatrix}\bu_2\\ \bw_2\\ \bz_2\end{bmatrix},
  \begin{bmatrix}\bu\\ \bw\\ \bz\end{bmatrix}
  \right)_{\bH}
  \\
  &\le
  -(1-\varepsilon)\|\bu\|_{1,\Omega_f}^2
  -
  (\omega_m-C_{\varepsilon,m})\|\bu\|_{0,\Omega_f}^2
  \le 0.
  \end{aligned}
\end{equation}
Thus $\mathcal{A}_m-\omega_m I$ is dissipative (equivalently,
$\omega_m I-\mathcal{A}_m$ is accretive).

\section{Appendix: $C_{\epsilon, m}$ bound for dissipativity}
\label{appendix:dissip_bound}

\subsection*{Basic estimates for the trilinear form}

First recall some algebraic facts, namely for $\bomega\in \bV$ one has the skew identity
\begin{equation}\label{eq:skew_identity}
  b(\bomega;\bvarphi,\bvarphi)=0,
  \qquad \bvarphi\in \bSigma.
\end{equation}
where $b$ can be extended over $\bSigma$ instead of just $\bV$. In particular:
\[
  ((\bomega\cdot\nabla)\bvarphi,\bvarphi)_{\Omega_f}
  =\frac12\langle (\bomega\cdot\nu)|\bvarphi|^2\rangle_{\Gamma_s},
\]
because $\div \bomega=0$ and $\bomega=0$ on $\Gamma_f$, and this is exactly canceled by the boundary term in \eqref{eq:b_definition}.

We shall use the interpolation inequality (where $\bZ_0=D(\Lambda^\gamma)$):
\begin{equation}\label{eq:interpolation_Z_verA}
  \|\bh\|_{\bZ_0}
  =\|\Lambda^\gamma \bh\|_{\bZ_2}
  \le C \|\bh\|_{0,\Omega_f}^{1-2\gamma}\|\bh\|_{1, \Omega_f}^{2\gamma},
  \qquad \bh\in \bV.
\end{equation}
For $\gamma=3/8$ this becomes
\begin{equation}\label{eq:interpolation_three_fourths}
  \|\bh\|_{\bZ_0}
  \le C \|\bh\|_{0,\Omega_f}^{1/4}\|\bh\|_{1, \Omega_f}^{3/4}.
\end{equation}

We also will use the following estimates: For $\bZ_0=D(\Lambda^\gamma)$ with $3/8 \leq \gamma < 1$ in $n = 3$ ($1/4 < \gamma < 1$ in $n = 2$), there is a constant $C$ such that for all $\bomega, \bpsi, \bvarphi\in \bV$:
\begin{equation}\label{eq:X_trilinear_bound_verA}
  |b(\bomega;\bpsi,\bvarphi)|
  \le C\|\bomega\|_{\bZ_{0}}\|\bpsi\|_{1, \Omega_f}\|\bvarphi\|_{\bZ_0}.
\end{equation}
For this bound, we apply Lemma 3.4(1) of \cite{barbu2007existence}) with $s_1 = 2\gamma$, $s_2 = 0$, $s_3 = 2\gamma$ to get $\gamma \geq n/8$ a sufficient condition in dimension $n = 3$, and similarly for the boundary term, we apply Lemma 3.4(2) with $s_1 = 2\gamma$, $s_2 = 1$, $s_3 = 2\gamma$ to get the $\gamma > 1/4$ sufficient condition in $n = 2$. 
In particular using the skew-symmetry of $b$ for $\bomega$ in $\bV$:
\begin{equation}\label{eq:trilinear_estimate_1_verA}
  |b(\bh;\by,\bh)|
  \le C\|\by\|_{\bZ_0}\|\bh\|_{1, \Omega_f}\|\bh\|_{\bZ_0},
  \qquad \bh, \by\in \bV,
\end{equation}
and
\begin{equation}\label{eq:trilinear_estimate_2_verA}
  |b(\bv;\bv,\bh)|
  =|b(\bv;\bh,\bv)|
  \le C\|\bv\|_{\bZ_0}^2\|\bh\|_{1, \Omega_f},
  \qquad \bv,\bh\in \bV.
\end{equation}
For example, when $\bZ_0$ is the $H^{3/4}$-level space, \eqref{eq:trilinear_estimate_1_verA} gives:
\[
  |b(\bh;\by,\bh)|
  \le C\|\by\|_{\bZ_0}\|\bh\|_{1, \Omega_f}\|\bh\|_{\bZ_0}
  \le C\|\by\|_{\bZ_0}\|\bh\|_{1, \Omega_f}^{7/4}\|\bh\|_{0,\Omega_f}^{1/4}.
\]

\subsection{$C_{\epsilon, m}$ bound for dissipativity: truncation}
\label{appendix:dissip_bound_A}

We use the version of the truncation in \eqref{eq:Psi_definition}, with the alternate version (using fractional Sobolev spaces instead of the form operator) being equivalent. Also recall that in our form operator setup, we adopt for simplicity as in \eqref{duality_setup} that: \begin{equation*}\bZ_1 = \bH^{1}(\Omega_f) = D(\Lambda^{1/2}); \quad \bZ_2 = \bL^{2}(\Omega_f).\end{equation*}
We also use the notation $\bZ_{0} = D(\Lambda^{\gamma})$ for  $3/8 \leq \gamma < 1/2$: for example, $\gamma = 3/8$ corresponds with regularity of the fractional Sobolev space $\bH^{3/4}(\Omega_f)$.

\begin{myproposition}\label{prop:ceps_estimate}
For every $\varepsilon>0$ there is $C_{\varepsilon,m}>0$ such that
\begin{equation}\label{eq:ceps_estimate}
  \left|
  \left\langle \bB_m(\by)-\bB_m(\bz),\by-\bz\right\rangle
  \right|
  \le
  \varepsilon \|\by-\bz\|_{1, \Omega_f}^2
  +C_{\varepsilon,m}\|\by-\bz\|_{0,\Omega_f}^2,
\end{equation}
for all $\by,\bz\in \bV$.
\end{myproposition}

\begin{proof}
We first directly evaluate and get:
\begin{align}
\left\langle \bB_m(\by)- \bB_m(\bz),\by - \bz\right\rangle
&=\Psi_m(\by)b(\by;\by,\by - \bz)-\Psi_m(\bz)b(\bz;\bz,\by - \bz)\notag\\
&=\Psi_m(\by)\{b(\by;\by,\by - \bz)-b(\bz;\bz,\by - \bz)\}\notag\\
&\quad+\{\Psi_m(\by)-\Psi_m(\bz)\}b(\bz;\bz,\by - \bz).
\label{eq:Z_decomposition}
\end{align}
We denote the last two terms as (I) and (II):
\begin{equation*}
    \begin{split}
        (I) &\equiv \Psi_m(\by)\{b(\by;\by,\by - \bz)-b(\bz;\bz,\by - \bz)\},\\
        (II) &\equiv \{\Psi_m(\by)-\Psi_m(\bz)\}b(\bz;\bz,\by - \bz).
    \end{split}
\end{equation*}
To simplify notation, we define $\bh \equiv \by - \bz$. Then we consider two subcases: $\|\bz\|_{\bZ_0} \geq m$, and $\|\bz\|_{\bZ_0} \leq m$.

\bigskip
\noindent \textbf{Subcase 1:} $\|\bz\|_{\bZ_0} \geq m$. If $\|\bz\|_{\bZ_0}\ge m$, then also $\|\by\|_{\bZ_0}\ge m$, and hence
\[
  \Psi_m(\by)=\Psi_m(\bz)=0,
\]
where we are using the fact that $\gamma$ is such that $D(\Lambda^{\gamma}) \hookrightarrow \bH^{2\gamma}(\Omega_f)$ continuously for $\gamma < 1$, hence $\|\bu\|_{2\gamma, \Omega_f} \leq C \|\bu\|_{\bZ_0} \sim C \|\Lambda^{\gamma}\bu\|_{\bZ_2}$ using graph norm properties. The cutoff-difference term is then zero. Hence this is the trivial subcase, and we can assume subcase 2 below.

\bigskip
\noindent \textbf{Subcase 2.} This is the assumption that:
\begin{equation}\label{eq:z_Z_bound}
  \|\bz\|_{\bZ_0}<m.
\end{equation}
We then consider the two terms in \eqref{eq:Z_decomposition}, using the notation $\bh := \by - \bz$. First note that by trilinearity and the skew identity \eqref{eq:skew_identity} we have:
\begin{equation}
\begin{split}
  b(\by;\by,\bh)-b(\bz;\bz,\bh)
  &=b(\bz + \bh; \bz + \bh, \bh) - b(\bz; \bz, \bh)\\
  &= b(\bh;\by,\bh)+\cancel{b(\bz;\bh,\bh)} + \cancel{b(\bh; \bh, \bh)}.
\end{split}
\end{equation}
Using the above facts, we have for term (I):
\begin{equation}
\begin{split}
|(I)| = \left|
\Psi_m(\by)\{b(\by;\by,\bh)-b(\bz;\bz,\bh)\}
\right|
&=\left| \Psi_{m}(\by) b(\bh;\by;\bh)\right| \le C\|\by\|_{\bZ_0} \|\bh\|_{1, \Omega_f} \|\bh\|_{\bZ_0} \\
&\le C m\|\bh\|_{1, \Omega_f}\|\bh\|_{\bZ_0}\notag \le C m\|\bh\|_{1, \Omega_f}^{1 + 2\gamma}\|\bh\|_{0,\Omega_f}^{1 - 2\gamma},
\label{eq:main_term_bound}
\end{split}
\end{equation}
where we use \eqref{eq:trilinear_estimate_1_verA} and the fact that either $\Psi_{m}(\by) = 0$ (in which the term is zero), or $\Psi_{m}(\by) \neq 0$, in which:
\begin{equation}\label{eq:y_Z_bound}
  \|\by\|_{\bZ_0}=\|\Lambda^\gamma \by\|_{\bZ_2}<m.
\end{equation}

Then for term (II), we first consider a few bounds for $\Psi_{m}$ and the trilinear form. First by \eqref{eq:psi_lipschitz},
\begin{equation}\label{eq:Psi_lipschitz_bound}
  |\Psi_m(\by)-\Psi_m(\bz)|
  \le \frac{2}{m}\|\by-\bz\|_{\bZ_0}
  =\frac{2}{m}\|\bh\|_{\bZ_0}.
\end{equation}
By the skew identity $b(\bz;\bz,\bh)=-b(\bz;\bh,\bz)$, combined with \eqref{eq:trilinear_estimate_2_verA} and \eqref{eq:z_Z_bound} we get:
\begin{equation}\label{eq:bzzh_bound}
  |b(\bz;\bz,\bh)|
  \le C\|\bz\|_{\bZ_0}^2\|\bh\|_{1, \Omega_f}
  \le C m^2\|\bh\|_{1, \Omega_f}.
\end{equation}
Then altogether by using \eqref{eq:Psi_lipschitz_bound}, \eqref{eq:bzzh_bound} and then \eqref{eq:interpolation_Z_verA}, we get for term (II),
\begin{align}
|(II)| = \left|
\{\Psi_m(\by)-\Psi_m(\bz)\}b(\bz;\bz,\bh)
\right|
&\le C m\|\bh\|_{\bZ_0}\|\bh\|_{1, \Omega_f}\notag\\
&\le C m\|\bh\|_{1, \Omega_f}^{1 + 2\gamma}\|\bh\|_{0,\Omega_f}^{1 - 2\gamma}.
\label{eq:cutoff_term_bound}
\end{align}

Then from the bounds \eqref{eq:main_term_bound}, \eqref{eq:cutoff_term_bound} and \eqref{eq:Z_decomposition}, we obtain:
\begin{equation}\label{eq:pre_young_bound}
  \left|
  \left\langle \bB_m(\by)-\bB_m(\bz),\bh\right\rangle
  \right|
  \le C m\|\bh\|_{1, \Omega_f}^{1 + 2\gamma}\|\bh\|_{0,\Omega_f}^{1 - 2\gamma}.
\end{equation}
Young's inequality gives for every $\varepsilon>0$, with $p = \frac{2}{1 + 2\gamma}$ and $q = \frac{2}{1 - 2\gamma}$ (for example, $p = 8/7$ and $q = 8$ for $\gamma = 3/8$),
\begin{equation}\label{eq:young_final_2}
  C m\|\bh\|_{1, \Omega_f}^{1 + 2\gamma}\|\bh\|_{0,\Omega_f}^{1 - 2\gamma}
  \le
  \varepsilon\|\bh\|_{1, \Omega_f}^2+C_{\varepsilon,m}\|\bh\|_{0,\Omega_f}^2.
\end{equation}
Since $\bh=\by-\bz$, \eqref{eq:ceps_estimate} follows.
\end{proof}

\bibliographystyle{amsplain}
\bibliography{references}

@article{avalos2015rational,
  author  = {Avalos, George and Bucci, Francesca},
  title   = {Rational rates of uniform decay for strong solutions to a Fluid--Structure {PDE} system},
  journal = {J. Differential Equations},
  volume  = {258},
  number  = {12},
  pages   = {4398--4423},
  year    = {2015},
  doi     = {10.1016/j.jde.2015.01.037},
}

@article{avalos2014mixed,
  author  = {Avalos, George and Clark, Thomas J.},
  title   = {A mixed variational formulation for the well-posedness and numerical approximation of a {PDE} model arising in a {3--D} Fluid--Structure interaction},
  journal = {Evol. Equ. Control Theory},
  volume  = {3},
  number  = {4},
  pages   = {557--578},
  year    = {2014},
  doi     = {10.3934/eect.2014.3.557},
}

@article{avalos2008maximality,
  author  = {Avalos, George and Dvorak, Matthew},
  title   = {A new maximality argument for a coupled Fluid--Structure interaction, with implications for a divergence-free finite element method},
  journal = {Applicationes Mathematicae},
  volume  = {35},
  number  = {3},
  pages   = {259--280},
  year    = {2008},
  doi     = {10.4064/am35-3-2},
}

@article{avalos2025poroelastic,
  author  = {Avalos, George and Gurvich, Elena and Webster, Justin T.},
  title   = {Weak and strong solutions for a Fluid--Poroelastic--Structure interaction via a semigroup approach},
  journal = {Math. Methods Appl. Sci.},
  volume  = {48},
  number  = {4},
  pages   = {4057--4089},
  year    = {2025},
  doi     = {10.1002/mma.10533},
}

@article{avalos_mu_2026,
  author  = {Avalos, George and Mu, Yuhao},
  title   = {A revisiting of the pressure elimination for a fluid--structure PDE interaction and its implications},
  journal = {Appl. Math. Optim.},
  volume  = {94},
  number  = {2},
  pages   = {49},
  year    = {2026},
  doi     = {10.1007/s00245-026-10498-w},
}

@incollection{avalos2007semigroup,
  author    = {Avalos, George and Triggiani, Roberto},
  title     = {The coupled {PDE} system arising in Fluid/Structure interaction. {P}art {I}: {E}xplicit semigroup, generator and its spectral properties},
  booktitle = {Contemporary Mathematics},
  volume    = {440},
  pages     = {15--54},
  year      = {2007},
  publisher = {American Mathematical Society},
  doi       = {10.1090/conm/440/08475},
}

@article{avalos2009semigroup,
  author  = {Avalos, George and Triggiani, Roberto},
  title   = {Semigroup well-posedness in the energy space of a parabolic--hyperbolic coupled {Stokes--Lam{\'e}} {PDE} system of Fluid--Structure interaction},
  journal = {Discrete Contin. Dyn. Syst. Ser. S},
  volume  = {2},
  number  = {3},
  pages   = {417--447},
  year    = {2009},
  doi     = {10.3934/dcdss.2009.2.417},
}

@incollection{barbu2007existence,
  author    = {Barbu, Viorel and Gruji{\'c}, Zoran and Lasiecka, Irena and Tuffaha, Amjad},
  title     = {Existence of the energy-level weak solutions for a nonlinear Fluid--Structure interaction model},
  booktitle = {Contemporary Mathematics},
  volume    = {440},
  pages     = {55--82},
  year      = {2007},
  publisher = {American Mathematical Society},
  doi       = {10.1090/conm/440/08476},
}

@article{barbu2008smoothness,
  author  = {Barbu, Viorel and Gruji{\'c}, Zoran and Lasiecka, Irena and Tuffaha, Amjad},
  title   = {Smoothness of weak solutions to a nonlinear Fluid--Structure interaction model},
  journal = {Indiana Univ. Math. J.},
  volume  = {57},
  number  = {3},
  pages   = {1173--1207},
  year    = {2008},
  doi     = {10.1512/iumj.2008.57.3284},
}

@article{beirao2004strong,
  author  = {Beir{\~a}o da Veiga, Hugo},
  title   = {On the existence of strong solutions to a coupled fluid--structure evolution problem},
  journal = {J. Math. Fluid Mech.},
  volume  = {6},
  number  = {1},
  pages   = {21--52},
  year    = {2004},
  doi     = {10.1007/s00021-003-0082-5},
}

@incollection{bociu2011linearization,
  author    = {Bociu, Lorena and Zol{\'e}sio, Jean-Paul},
  title     = {Linearization of a coupled system of nonlinear elasticity and viscous fluid},
  booktitle = {Modern Aspects of the Theory of Partial Differential Equations},
  pages     = {93--120},
  year      = {2011},
  publisher = {Springer Basel},
  doi       = {10.1007/978-3-0348-0069-3_6},
}

@article{bociu2015linearization,
  author  = {Bociu, Lorena and Toundykov, Daniel and Zol{\'e}sio, Jean-Paul},
  title   = {Well-posedness analysis for a linearization of a Fluid--Elasticity interaction},
  journal = {SIAM J. Math. Anal.},
  volume  = {47},
  number  = {3},
  pages   = {1958--2000},
  year    = {2015},
  doi     = {10.1137/140970689},
}

@phdthesis{boulakia2004these,
  author  = {Boulakia, Muriel},
  title   = {Mod{\'e}lisation et analyse math{\'e}matique de probl{\`e}mes d'interaction Fluide--Structure},
  school  = {Universit{\'e} de Versailles--Saint-Quentin-en-Yvelines},
  year    = {2004},
}

@article{chueshov2013unsteady,
  author  = {Chueshov, Igor and Ryzhkova, Iryna},
  title   = {Unsteady interaction of a viscous fluid with an elastic shell modeled by full von {K}arman equations},
  journal = {J. Differential Equations},
  volume  = {254},
  number  = {4},
  pages   = {1833--1862},
  year    = {2013},
  doi     = {10.1016/j.jde.2012.11.006},
}

@book{constantin1988navier,
  author    = {Constantin, Peter and Foia{\c{s}}, Ciprian},
  title     = {{Navier--Stokes Equations}},
  publisher = {University of Chicago Press},
  address   = {Chicago},
  year      = {1988},
}

@article{coutand2005motion,
  author  = {Coutand, Daniel and Shkoller, Steve},
  title   = {Motion of an elastic solid inside an incompressible viscous fluid},
  journal = {Arch. Rational Mech. Anal.},
  volume  = {176},
  number  = {1},
  pages   = {25--102},
  year    = {2005},
  doi     = {10.1007/s00205-004-0340-7},
}

@article{desjardins2001weak,
  author  = {Desjardins, Beno{\^\i}t and Esteban, Maria J. and Grandmont, C{\'e}line and Le Tallec, Patrick},
  title   = {Weak solutions for a fluid--elastic structure interaction model},
  journal = {Rev. Mat. Complut.},
  volume  = {14},
  number  = {2},
  pages   = {523--538},
  year    = {2001},
  doi     = {10.5209/rev_REMA.2001.v14.n2.17030}
}

@article{du2003analysis,
  author  = {Du, Qiang and Gunzburger, Max D. and Hou, L. S. and Lee, J.},
  title   = {Analysis of a linear Fluid--Structure interaction problem},
  journal = {Discrete Contin. Dyn. Syst.},
  volume  = {9},
  number  = {3},
  pages   = {633--650},
  year    = {2003},
  doi     = {10.3934/dcds.2003.9.633},
}

@phdthesis{dvorak2008_phd,
  author = {Dvorak, Matthew},
  title  = {Qualitative and quantitative analysis of a fluid--structure interactive partial differential equation model},
  school = {University of Nebraska--Lincoln},
  address= {Lincoln, NE},
  year   = {2008},
}

@article{feireisl2003rigid,
  author  = {Feireisl, Eduard},
  title   = {On the motion of rigid bodies in a viscous incompressible fluid},
  journal = {J. Evol. Equ.},
  volume  = {3},
  pages   = {419--441},
  year    = {2003},
  doi     = {10.1007/978-3-0348-7924-8_23},
}

@article{fernandez2003block,
  author  = {Fern{\'a}ndez, Miguel A. and Moubachir, Marwan},
  title   = {An exact {Block--Newton} algorithm for solving Fluid--Structure interaction problems},
  journal = {C. R. Acad. Sci. Paris, Ser. I},
  volume  = {336},
  number  = {8},
  pages   = {681--686},
  year    = {2003},
  doi = {10.1016/S1631-073X(03)00151-1},
}

@article{geredeli2025_spectral,
  author  = {Geredeli, Pelin G.},
  title   = {Spectral analysis and asymptotic decay of the solutions to multilayered structure--{S}tokes fluid interaction {PDE} system},
  journal = {J. Differential Equations},
  volume  = {427},
  pages   = {1--25},
  year    = {2025},
  doi     = {10.1016/j.jde.2025.01.080},
}

@book{girault1986fem,
  author    = {Girault, Vivette and Raviart, Pierre-Arnaud},
  title     = {{Finite Element Methods for the Navier--Stokes} Equations: Theory and Algorithms},
  publisher = {Springer-Verlag},
  address   = {Berlin},
  year      = {1986},
}

@article{grandmont2002existence,
  author  = {Grandmont, C{\'e}line},
  title   = {Existence for a three-dimensional steady state fluid--structure interaction problem},
  journal = {J. Math. Fluid Mech.},
  volume  = {4},
  number  = {1},
  pages   = {76--94},
  year    = {2002},
  doi     = {10.1007/s00021-002-8536-9},
}

@article{ignatova2014nonlinearity,
  author  = {Ignatova, Mihaela and Kukavica, Igor and Lasiecka, Irena and Tuffaha, Amjad},
  title   = {On well-posedness and small data global existence for an interface-damped free-boundary Fluid--Structure model},
  journal = {Nonlinearity},
  volume  = {27},
  number  = {3},
  pages   = {467--499},
  year    = {2014},
  doi     = {10.1088/0951-7715/27/3/467},
}

@book{kesavan1989topics,
  author    = {Kesavan, S.},
  title     = {{Topics in Functional Analysis and Applications}},
  publisher = {Wiley--Eastern},
  address   = {New Delhi},
  year      = {1989},
}

@article{kukavica2024local,
  author  = {Kukavica, Igor and Li, Linfeng and Tuffaha, Amjad},
  title   = {On the local existence of solutions to the fluid-structure interaction problem with a free interface},
  journal = {Applied Mathematics \& Optimization},
  volume  = {90},
  number  = {3},
  pages   = {53},
  year    = {2024},
  doi     = {10.1007/s00245-024-10195-6},
  note    = {Paper No. 53, 31 pp.}
}

@article{kukavica2011strong,
  author  = {Kukavica, Igor and Tuffaha, Amjad and Ziane, Mohammed},
  title   = {Strong solutions to a {Navier--Stokes--Lam{\'e}} system on a domain with a non-flat boundary},
  journal = {Nonlinearity},
  volume  = {24},
  number  = {1},
  pages   = {159--176},
  year    = {2011},
  doi     = {10.1088/0951-7715/24/1/008}
}

@article{lasiecka2009riccati,
  author  = {Lasiecka, Irena and Tuffaha, Amjad},
  title   = {Riccati theory and singular estimates for a Bolza control problem arising in linearized fluid--structure interaction},
  journal = {Systems Control Lett.},
  volume  = {58},
  number  = {7},
  pages   = {499--509},
  year    = {2009},
  doi     = {10.1016/j.sysconle.2009.02.010},
}

@book{lions1969quelques,
  author    = {Lions, Jacques-Louis},
  title     = {{Quelques M{\'e}thodes de R{\'e}solution des Probl{\`e}mes aux Limites Non--Lin{\'e}aires}},
  publisher = {Dunod},
  address   = {Paris},
  year      = {1969},
}

@book{lions1972nhbvp,
  author    = {Lions, Jacques-Louis and Magenes, Enrico},
  title     = {{Non--Homogeneous Boundary Value Problems and Applications. Vol.~I}},
  publisher = {Springer--Verlag},
  address   = {Berlin--New York},
  year      = {1972},
}

@book{mclean2000strongly,
  author    = {McLean, William C. H.},
  title     = {{Strongly Elliptic Systems and Boundary Integral Equations}},
  publisher = {Cambridge University Press},
  address   = {Cambridge},
  year      = {2000},
}

@book{moubachir2006moving,
  author    = {Moubachir, Marwan and Zol{\'e}sio, Jean-Paul},
  title     = {Moving Shape Analysis and Control:
               Applications to Fluid Structure Interactions},
  publisher = {Chapman \& Hall/CRC},
  address   = {Boca Raton, FL},
  year      = {2006},
  doi       = {10.1201/9781420003246},
}

@article{raymond2014fsi,
  author  = {Raymond, Jean-Pierre and Vanninathan, Muthusamy},
  title   = {A fluid--structure model coupling the {N}avier--{S}tokes equations and the {L}am{\'e} system},
  journal = {J. Math. Pures Appl.},
  volume  = {102},
  number  = {3},
  pages   = {546--596},
  year    = {2014},
  doi     = {10.1016/j.matpur.2013.12.004},
}

@book{sell2002dynamics,
  author    = {Sell, George R. and You, Yuncheng},
  title     = {Dynamics of Evolutionary Equations},
  series    = {Applied Mathematical Sciences},
  volume    = {143},
  publisher = {Springer},
  address   = {New York},
  year      = {2002},
  doi       = {10.1007/978-1-4757-5037-9},
}

@book{sohr2012navier,
  author    = {Sohr, Hermann},
  title     = {{The Navier--Stokes Equations: An Elementary Functional Analytic Approach}},
  series    = {Birkh{\"a}user Advanced Texts},
  publisher = {Birkh{\"a}user},
  address   = {Basel},
  year      = {2001},
  doi       = {10.1007/978-3-0348-8255-2},
}

@article{sviridyuk2022avalostr,
  author  = {Sviridyuk, Georgy A. and Sukacheva, Tamara G.},
  title   = {The {Avalos--Triggiani} problem for the linear {Oskolkov} system and a system of wave equations},
  journal = {Comput. Math. Math. Phys.},
  volume  = {62},
  number  = {3},
  pages   = {427--431},
  year    = {2022},
  doi     = {10.1134/S0965542522020105},
}

@article{yoshida1984nonlinear,
  author  = {Yoshida, Zensho and Giga, Yoshikazu},
  title   = {A nonlinear semigroup approach to the {Navier--Stokes} system},
  journal = {Communications in Partial Differential Equations},
  volume  = {9},
  number  = {3},
  pages   = {215--230},
  year    = {1984},
  doi     = {10.1080/03605308408820331},
}

\end{document}